\documentclass[11pt,letterpaper]{article}
\usepackage[margin=1in]{geometry}
\usepackage{amsmath,amsthm,amssymb}
\usepackage[T1]{fontenc}
\usepackage{lmodern}
\usepackage{xcolor}
\usepackage{graphicx}
\usepackage{enumitem}
\usepackage[hypertexnames=false, colorlinks=true,allcolors=black]{hyperref}
\usepackage{aliascnt}
\usepackage{cleveref}

\numberwithin{equation}{section}
\newtheorem{mainthm}{Theorem}

\newtheorem{maincorB}{Corollary}

\newtheorem{maincor}{Corollary}

\newaliascnt{lemma}{theorem}\newtheorem{lemma}[lemma]{Lemma}\aliascntresetthe{lemma}
\newaliascnt{proposition}{theorem}\newtheorem{proposition}[proposition]{Proposition}\aliascntresetthe{proposition}
\newaliascnt{corollary}{theorem}\aliascntresetthe{corollary}
\theoremstyle{definition}
\newaliascnt{definition}{theorem}\newtheorem{definition}[definition]{Definition}\aliascntresetthe{definition}
\theoremstyle{remark}
\newaliascnt{remark}{theorem}\newtheorem{remark}[remark]{Remark}\aliascntresetthe{remark}
\theoremstyle{plain}
\crefname{mainthm}{Theorem}{Theorems}
\crefname{maincorB}{Corollary}{Corollaries}
\crefname{maincor}{Corollary}{Corollaries}
\crefname{theorem}{Theorem}{Theorems}
\crefname{lemma}{Lemma}{Lemmas}
\crefname{proposition}{Proposition}{Propositions}
\crefname{corollary}{Corollary}{Corollaries}
\crefname{definition}{Definition}{Definitions}
\crefname{remark}{Remark}{Remarks}

\newcommand{\T}{\mathbb{T}}
\newcommand{\R}{\mathbb{R}}
\newcommand{\C}{\mathbb{C}}
\newcommand{\spec}{\operatorname{spec}}
\newcommand{\ab}{\mathrm{ab}}
\newcommand{\Ugp}{\mathbb{U}} % unitary group

\title{The maximal abelian cover of a graph has the largest spectrum
  and, often, no gaps}
\author{Gregory Berkolaiko
  \and Dan S. Borgnia \and Matthew Faust
 }
\date{\today}

\begin{document}
\maketitle

\begin{abstract}
  Consider a periodic Schr\"odinger operator on a cover of a finite graph
  $G$, that is, the lift of a weighted adjacency operator with a potential
  on the vertices of $G$. Among the abelian covers, it is well known from Floquet theory that the maximal one, $G^\ab$, has the
  largest spectrum and contains the spectrum of all other abelian covers. Here, we prove that $G^\ab$ has the largest spectrum among all covers of $G$,
  finite or infinite, with or without symmetry. More generally, no
  spectrum outside that of $G^\ab$ can be produced by placing arbitrary
  unitary operators on the edges of $G$, which resolves a conjecture of
  Bordenave and Garza-Vargas. 
  
  It follows that in every spectral gap of
  $G^\ab$ the integrated density of states takes the same value for all
  finite and all normal covers. Another consequence is that for reversible random walks, the spectrum of $G^\ab$ often has no gaps at all: it is the whole interval $[-1,1]$ if no
  step of the walk on $G$ has probability greater than $\frac12$. For the
  simple random walk on graphs without vertices of degree one, this proves a
  conjecture of Higuchi and Shirai.

  The proofs are based on eigenvector oscillation theorems and on a
  local-to-global principle: for generic data, the Morse index of a
  critical point of a magnetic band bounds the number of eigenvalues below
  and above the critical value for every choice of edge unitaries.
\end{abstract}

\section{Introduction}
\label{sec:intro}

Let $G$ be a finite connected graph, possibly with loops and parallel
edges. Its \emph{maximal abelian cover} $G^\ab$ is the connected cover
corresponding to the commutator subgroup of $\pi_1(G)$; its deck group
is $H_1(G;\mathbb Z)\cong\mathbb Z^{\beta}$, where $\beta=|E|-|V|+1$ is the Betti number of the graph. It is the largest abelian cover, i. e., every connected normal cover of $G$ with an abelian deck group is a quotient of $G^\ab$. An explicit construction
is given in \cref{sec:maxab} and Fig.~\ref{fig:maxab}. 

By the abelian Floquet decomposition \cite[Chapter~4]{BerKuc_graphs},
\cite[\S~9.7]{Sunada_TopologicalCrystallography}, the spectrum of a periodic
operator on $G^\ab$ is the union of the spectra of finite magnetic matrices on
$G$, over all choices of magnetic phases (quasimomenta) on the edges. Higuchi and Shirai \cite[Problem~C and Conjecture~3.5]{HS99} conjectured
that if $G$ has no vertices of degree one, then the normalized Laplacian of
$G^\ab$ has spectrum $[0,2]$, that is, it has no spectral gaps; see
\cite[p.~36]{HS04} for the corrected conjecture. \Cref{thm:no-gaps} covers
this conjecture and extends it to weighted random walks. 

The approach of this paper is to replace the scalar (magnetic) phases by the larger family of unitary matrices of arbitrary dimension, where the resulting operators are called \emph{unitary lifts}. For the spectrum of a periodic operator to contain a prescribed point, the choice of scalar phase on each edge of the graph cannot be made independently, but instead requires a global solution to a set of consistency conditions. However, the family of unitary lifts has more degrees of freedom on each edge, allowing us to solve the constraints independently at each vertex. In this way, the no-gap statement (\cref{thm:no-gaps}) follows directly from the construction of an explicit $2\times2$ unitary lift, whose spectrum contains a prescribed point, together with a conjecture of Bordenave and Garza-Vargas
\cite{BorGar_pc26}: no unitary lift (and, in particular, no cover) of $G$ has spectrum outside that of $G^\ab$, and,
more generally, no such spectrum can be produced by placing arbitrary unitary
operators on the edges of $G$. \Cref{thm:containment} proves this conjecture.

We obtain \Cref{thm:containment} from \Cref{thm:local-global}: the Morse data of a magnetic band at a critical point give a bound on the eigenvalue counts of every unitary lift. As a consequence, any local extremum satisfying the hypotheses of \cref{thm:local-global} is also a global extremum, not only over the magnetic phases but also over all unitary lifts. \Cref{cor:IDS} gives a similar bound on the
integrated density of states of every normal cover of $G$, the
universal cover included.

Finally, \Cref{thm:local-global} rests on
oscillation theory (\cref{thm:oscillation}): at a
critical point of a band, the signs of the eigenvector across the edges
are controlled by the Morse data of the band. \Cref{thm:oscillation} is an extension to graphs with loops and parallel edges of a theorem by Alon, Berkolaiko and Goresky \cite{ABG2025}, which itself extends
the nodal--magnetic theorems of Berkolaiko \cite{Berkolaiko2013} and Colin de
Verdi\`ere \cite{CdV2013}. 

Each of \cref{thm:no-gaps,thm:containment,thm:local-global} is deduced from
the next one, but the proofs are given in the logical order, starting with
\cref{thm:oscillation}.

\subsection{The no-gap theorem}
\label{sec:intro-no-gaps}

Let $G=(V,E)$ be a graph as above. We follow the convention of Serre \cite{Serre_Trees}: each
combinatorial edge comes as a pair $e,\bar e$ of opposite directions
(sometimes called half-edges, see, e.g., \cite{Bor_asens20}). The set of all directed edges is denoted
by $\vec E$, so that $|\vec E|=2|E|$. A directed edge $e\in\vec E$ goes
from its origin $o(e)$ to its terminus $t(e)$, and $o(\bar e)=t(e)$. For a
loop $e$ at $v$ we have $o(e)=t(e)=v$, but still $\bar e\ne e$. We write
$e=(v,w)$ if $o(e)=v$ and $t(e)=w$; there may be several such edges. The
same letter $e$ denotes a directed edge and the corresponding element of
$E$ whenever the choice of the direction does not matter.

Let $w\colon E\to(0,\infty)$ be edge weights (conductances), with
$w_{\bar e}=w_e$. The weighted degree is $D_w(v)=\sum_{o(e)=v}w_e$. Here
and below, such a sum runs over $e\in\vec E$, so a loop at $v$ is
counted twice, and parallel edges are counted separately. The weighted random walk on $G$
with conductances $w$ (see, e.g., \cite[Sec.~9.1]{LevinPeres_markovmixing})
leaves $v$ along the edge $e$, $o(e)=v$, with probability
\begin{equation}
  \label{eq:transition-prob}
  p(v,e)=\frac{w_e}{D_w(v)} .
\end{equation}
This walk is \emph{reversible}: $D_w(v)\,p(v,e)=w_e$ is the same from
either end of $e$. Here and below, a superscript $\ab$ on an operator denotes the operator
on $G^\ab$ obtained by lifting the data from $G$; we keep writing $D_w$
and $p$ for the lifted weighted degree and transition probabilities. Let $P_w^\ab$ be the
transition operator of the lifted walk and $A_w^\ab$ the weighted
adjacency operator,
\begin{equation}
  \label{eq:transition-operator}
  (P_w^\ab f)(u)=\sum_{o(e)=u}p(u,e)\,f\bigl(t(e)\bigr),
  \qquad
  (A_w^\ab f)(u)=\sum_{o(e)=u}w_e\,f\bigl(t(e)\bigr),
\end{equation}
the sums running over the directed edges $e$ of $G^\ab$ with origin $u$,
so that $P_w^\ab=D_w^{-1}A_w^\ab$. 

\begin{mainthm}[No gaps]
  \label{thm:no-gaps}
  Let $G$ be a finite connected graph with at least one edge, allowing loops and parallel
  edges, with edge weights $w\colon E\to(0,\infty)$ such that
  \begin{equation}
    \label{eq:half-condition}
    p(v,e)\le\tfrac12
    \qquad\text{for every } v\in V \text{ and every } e\in\vec E
    \text{ with } o(e)=v.
  \end{equation}
  Then the transition operator of the lifted walk satisfies
  \begin{equation}
    \label{eq:no-gaps}
    \spec P_w^\ab=[-1,1].
  \end{equation}
\end{mainthm}
Equivalently, \Cref{thm:no-gaps} can be stated for normalized weighted Laplacian: Because the walk is reversible, $P_w^\ab$ is self-adjoint on the weighted space $\ell^2\bigl(V(G^\ab),D_w\bigr)$ and
unitarily equivalent to $B_w^\ab=D_w^{-1/2}A_w^\ab D_w^{-1/2}$ on
$\ell^2\bigl(V(G^\ab)\bigr)$. The operator $I-B_w^\ab$ is the weighted
normalized Laplacian of $G^\ab$, which therefore has spectrum $[0,2]$. 

For unit weights, $p(v,e)=1/\deg v$, and \eqref{eq:half-condition} says that
every vertex has degree at least two, where a loop counts twice. Thus,
\cref{thm:no-gaps} fully resolves the conjecture of Higuchi and Shirai in its
final form \cite[p.~36]{HS04}. For graphs with all degrees even,
Higuchi and Shirai \cite[Proposition~3.6]{HS99} proved their conjecture by
using a constant vector and choosing the quasimomenta based on an Euler
circuit. In \cref{sec:proof-no-gaps}, we lift this construction to all graphs and weights satisfying
\eqref{eq:half-condition} by replacing the quasimomenta with $2\times2$
unitary matrices and applying
\cref{thm:containment}, discussed next.

\subsection{Unitary lifts}
\label{sec:intro-containment}

Let $G=(V,E)$ be as before, and let $N=|V|$. The data $(q,h)$ on $G$ are a potential
$q\in\R^V$ and edge coefficients $h\in(0,\infty)^E$, with $h_{\bar e}=h_e$.
\begin{definition}[Edge Unitaries]
For a Hilbert space $\mathcal H\ne0$ of any dimension, let $\Ugp(\mathcal H)$ be the group of unitary operators on $\mathcal H$. \emph{Edge unitaries} are operators $U_e\in\Ugp(\mathcal H)$,
$e\in\vec E$, such that $U_{\bar e}=U_e^*$. 
\end{definition}
On the graph $G$, the specific edge unitaries are determined by their values on one direction of every edge $e$; we fix such a choice of directions and write $U\in\Ugp(\mathcal H)^E$. 
\begin{definition}[Unitary Lift]
The \emph{unitary lift} $H_U$ is the
bounded self-adjoint operator on $\mathcal H^V$ given by
\begin{equation}
  \label{eq:H-U}
  (H_Uf)(v)=q_vf(v)+\sum_{o(e)=v}h_eU_ef\bigl(t(e)\bigr),
  \qquad f\in\mathcal H^V .
\end{equation}
\end{definition}
If $G$ is simple, the blocks of $H_U$ are $(H_U)_{vv}=q_vI$,
$(H_U)_{vw}=h_eU_e$ for $e=(v,w)$, and zero otherwise. In general, parallel
edges add their contributions, and a loop $e$ at $v$ contributes
$h_e(U_e+U_e^*)$ to the diagonal block at $v$. If $\mathcal H=\C^s$, we write $\Ugp(s)$ for
$\Ugp(\mathcal H)$. Then $H_U$ is a Hermitian $sN\times sN$ matrix with
eigenvalues $\lambda_1(H_U)\le\dots\le\lambda_{sN}(H_U)$.
The edge unitaries $U_e$ are not assumed to commute.

\begin{remark}
If every $U_e$ is a permutation matrix,
$H_U$ is the operator on an $s$-sheeted cover of $G$, an $s$-lift in the
sense of \cite{BorCol_am19}. Random unitary lifts, with Haar-distributed
$U_e$, appear without a name in the later work of Bordenave and Collins
on polynomials in random unitaries with matrix coefficients
\cite{BorCol_im24,BorCol_prep23}. Related objects are known under other
names: gain graphs, with gains in a group \cite{Zas_jctb89}; the
connection Laplacian, with orthogonal $U_e$ \cite{SinWu_cpam12}, whose
bottom eigenvalues measure the frustration of the synchronization
problem \cite{BanSinSpi_simax13}; the
vector bundle Laplacian, where $U_e$ is the parallel transport of a
connection \cite{Ken_ap11}; and the gauge-covariant hopping operator of
lattice gauge theory, where $U\in \Ugp(s)^E$ is the gauge field
\cite{Wil_prd74}.
\end{remark}

\begin{definition}[Magnetic Phase Operator]\label{def:scalarhamiltonian}
The case $s=1$ is the magnetic matrix
\begin{equation}
  \label{eq:H-theta}
  H_\alpha:=H_U,\qquad U_e=e^{\mathrm i\alpha_e},\qquad
  \alpha\in\T^E:=(\R/2\pi\mathbb Z)^E,
\end{equation}
where $\alpha_{\bar e}=-\alpha_e$, with eigenvalues $\lambda_1(\alpha)\le\dots\le\lambda_N(\alpha)$; we call
the continuous function $\lambda_k\colon\T^E\to\R$ the $k$-th
\emph{band}, and use the conventions $\lambda_0\equiv-\infty$ and
$\lambda_{N+1}\equiv+\infty$. 
\end{definition}

Let $H^\ab$ denote the operator on
$G^\ab$ obtained by lifting the data $(q,h)$ from $G$. By the abelian
Floquet decomposition (\cref{sec:floquet}),
\begin{equation}
  \label{eq:Floquet}
  \spec H^\ab=\bigcup_{\alpha\in\T^E}\spec H_\alpha.
\end{equation}

Every abelian cover of $G$ is a quotient of $G^\ab$
\cite[Theorem~6.1]{Sunada_TopologicalCrystallography}, and its spectrum is
contained in $\spec H^\ab$ by \eqref{eq:Floquet}, since its Floquet phases
form a subset of $\T^E$. More generally, if $Y\to X$ is a normal covering with amenable deck group, the spectrum of the operator on $X$ is contained in that of its lift to $Y$. Here, amenability lets us make boundary errors negligible in the thermodynamic limit, so every energy in the spectrum of $X$ survives on $Y$. For the Laplacian on manifolds, see Sunada \cite[Theorem~I and Proposition~7]{Sun_lnm88}. 

One would therefore expect more spectrum on amenable covers larger than $G^\ab$. Surprisingly, this does not happen: the spectrum of any unitary lift $H_U$, and hence of an \emph{arbitrary} cover of $G$, satisfies
\begin{equation}
  \label{eq:containment-intro}
  \spec H_U\subseteq\spec H^\ab .
\end{equation}
This is the content of the next theorem, which resolves a conjecture of
Bordenave and Garza-Vargas \cite{BorGar_pc26}, who also proved the reduction of the case of an
arbitrary Hilbert space to the case $\mathcal H=\C^2$.

\begin{mainthm}[Unitary lifts add no spectrum]
  \label{thm:containment}
  Let $G$ be a finite connected graph, possibly with loops and parallel
  edges, with arbitrary data $q\in\R^V$, $h\in(0,\infty)^E$, and let
  $\mathcal H\ne0$ be a Hilbert space of any dimension. Then
  \begin{equation}
    \label{eq:containment-equality}
    \bigcup_{U\in\Ugp(\mathcal H)^E}\spec H_U=\spec H^\ab .
  \end{equation}
\end{mainthm}

As mentioned above, \cref{thm:containment} applies to every cover of $G$,
finite or infinite. Let $\pi\colon X\to G$ be a covering, and let $H_X$ be
the lift of the data $(q,h)$ to $X$, defined as in \eqref{eq:Hab}. If all
fibers of $\pi$ are identified with one set $S$, every edge of $G$ acts by a
permutation of $S$, and $H_X$ is the unitary lift with the corresponding
permutation operators $U_e$ on $\ell^2(S)$. Hence
$\spec H_X\subseteq\spec H^\ab$, for the universal cover in particular.
If $X$ is a normal cover of $G$ with an amenable deck group $\Gamma$, and
$X$ covers $G^\ab$, then the opposite inclusion also holds, and
$\spec H_X=\spec H^\ab$. Indeed, $H_X$ and $H^\ab$ are given by the same
matrix over the group ring of $\Gamma$, acting through the regular
representations of $\Gamma$ and of its quotient $H_1(G;\mathbb Z)$. Since
$\Gamma$ is amenable, the second representation is weakly contained in the
first \cite[p.~267]{Sun_lnm88}, which gives the inclusion of the spectra.

A consequence of \cref{thm:containment} is that the gaps of $\spec H^\ab$
stay open when the edge unitaries are deformed, so the fraction of the
spectrum below a gap cannot change. For $U\in\Ugp(s)^E$ this fraction is
given by the \emph{normalized counting function}
\begin{equation}
  \label{eq:counting}
  \mathcal N_U(x)=\frac{1}{sN}\,\#\{j:\ \lambda_j(H_U)\le x\},
  \qquad x\in\R .
\end{equation}
For infinite covers, let
$\pi\colon X\to G$ be a \emph{normal} covering, that is, a connected
covering whose deck group $\Gamma$, finite or infinite, acts transitively
on each fiber. The \emph{integrated density of states} of $H_X$ is
\begin{equation}
  \label{eq:IDS}
  \mathcal N_X(x)=\frac1N\sum_{v\in V}
  \bigl\langle\delta_{\hat v},\,\mathbf 1_{(-\infty,x]}(H_X)\,\delta_{\hat v}\bigr\rangle,
  \qquad x\in\R ,
\end{equation}
where $\hat v\in\pi^{-1}(v)$ and the summand does not depend on this
choice, since the deck group commutes with $H_X$. See
\cite{MatYat_jfa02} for graphs with a free cocompact group action,
\cite[Section~4]{AviBreSim_am20} for trees, and \cite{LenPeyVes_mpag07}
for a general setting. For a normal cover with
$s$ sheets, $\mathcal N_X$ is the normalized counting function
\eqref{eq:counting} of a unitary lift with permutation matrices $U_e$.

\begin{maincorB}[Gap labels]
  \label{cor:gap-labels}
  Let $G$ be a finite connected graph, possibly with loops and parallel
  edges, with arbitrary data $q\in\R^V$, $h\in(0,\infty)^E$. Let $I$ be a gap of $\spec H^\ab$, that
  is, a maximal open interval disjoint from $\spec H^\ab$, and let $k$ be
  the number of eigenvalues of $H_\alpha$ below $I$, which is the same for all
  $\alpha\in\T^E$. Then
  \begin{equation}
    \label{eq:gap-label}
    \mathcal N_U\equiv\frac kN
    \qquad\text{and}\qquad
    \mathcal N_X\equiv\frac kN
    \qquad\text{on } I,
  \end{equation}
  for every $s\ge1$ and $U\in\Ugp(s)^E$, and for every normal covering
  $X\to G$.
\end{maincorB}

Thus every gap of $\spec H^\ab$ keeps the same label in every lift by
matrices: exactly $sk$ eigenvalues of $H_U$ lie below the gap. The label
$k/N$ can be computed from any $U$, and the simplest choice is the matrix
we started with, the real symmetric $H_0$ (that is, $H_\alpha$ at $\alpha=0$)
with potential $q$ and edge
coefficients $h_e$. It is also the value of the integrated density of states of
$H^\ab$ in the gap, the case $X=G^\ab$ of the corollary. Every finite cover is a lift by permutation
matrices, so the corollary covers all finite covers and all normal covers
of $G$, including the universal cover. The same proof applies whenever the
$U_e$ lie in a von Neumann algebra with a tracial state.

\Cref{thm:containment} is derived in
\cref{sec:proof-containment} from \cref{thm:local-global} below, and
\cref{cor:gap-labels} from \cref{thm:containment} in
\cref{sec:proof-gap-labels}.

\subsection{Local to global}
\label{sec:intro-local-global}

For a magnetic phase $\alpha_{0} \in \T^E$ such that $\lambda=\lambda_k(\alpha_0)$
is a simple eigenvalue of $H_{\alpha_0}$, we have that $\lambda_k$ is real
analytic near $\alpha_0$. If, moreover, $\alpha_0$ is a critical point
of $\lambda_k$, we denote by $i_-(\alpha_0)$ and $i_+(\alpha_0)$ the
numbers of negative and positive eigenvalues of the Hessian of
$\lambda_k$ at $\alpha_0$, a quadratic form on $\R^E$; zero eigenvalues
of the Hessian are not counted. Note that the Hessian may have many zero eigenvalues, e. g., the vertex gauge (\cref{sec:gauge}) produces at least
$N-1$ of them. At a local maximum $i_+(\alpha_0)=0$, and at a local
minimum $i_-(\alpha_0)=0$.

The data $(q,h)$ are called \emph{generic} if they satisfy the
conditions of \cref{def:generic}. We show in \cref{lem:generic-dense} that the \emph{not}-generic data form a set of measure zero in $\R^V\times(0,\infty)^E$.

\begin{mainthm}[Local to global]
  \label{thm:local-global}
  Let $G$ be a finite connected graph, allowing loops and parallel
  edges, with generic data $(q,h)$. Let $\alpha_0\in\T^E$ be such that
  \begin{enumerate}[label=(C\arabic*), ref=(C\arabic*)]
    \item \label{item:C-simple} $\lambda=\lambda_k(\alpha_0)$ is a simple eigenvalue of
      $H_{\alpha_0}$;
    \item \label{item:C-critical} $\alpha_0$ is a critical point of $\lambda_k$, that is,
      $\nabla_\alpha\lambda_k(\alpha_0)=0$;
    \item \label{item:C-zeros} every zero of the eigenvector $f$ of $\lambda$ has a
      neighbor in $G$ where $f$ is nonzero.
  \end{enumerate}
  Let $i_\pm=i_\pm(\alpha_0)$. Then for every $s\ge1$ and every
  $U\in \Ugp(s)^E$,
  \begin{equation}
    \label{eq:local-global}
    \lambda_{s(k-i_+)}(H_U)\ \le\ \lambda\ \le\ \lambda_{s(k-1+i_-)+1}(H_U),
  \end{equation}
  with the conventions $\lambda_j(H_U)=-\infty$ for $j\le0$ and
  $\lambda_j(H_U)=+\infty$ for $j>sN$.
\end{mainthm}

At a local maximum of $\lambda_k$ we have $i_+=0$, and the left
inequality in \eqref{eq:local-global} reads
\begin{equation}
  \label{eq:local-global-max}
  \lambda_{sk}(H_U)\le\lambda .
\end{equation}
Local information about $\lambda_k$ near $\alpha_0$ thus gives a global
bound: $\lambda$ is the maximum of $\lambda_k$ over all of $\T^E$ (take
$s=1$), and moreover every unitary lift, of any size $s$, has at least
$sk$ of its $sN$ eigenvalues at or below $\lambda$. Local minima give lower bounds in
the same way, through the right inequality in \eqref{eq:local-global}.
At a saddle point, the left inequality has content if $i_+<k$, and the
right one if $i_-\le N-k$, see the example in \cref{sec:ex-dumbbell}.

In terms of the normalized counting function \eqref{eq:counting}, the
bounds \eqref{eq:local-global} are equivalent to
\begin{equation}
  \label{eq:counting-window}
  \frac{k-i_+}{N}\ \le\ \mathcal N_U(\lambda)
  \qquad\text{and}\qquad
  \mathcal N_U(\lambda-0)\ \le\ \frac{k-1+i_-}{N},
\end{equation}
where $\mathcal N_U(\lambda-0)=\lim_{x\uparrow\lambda}\mathcal N_U(x)$ is
the fraction of the eigenvalues of $H_U$ strictly below $\lambda$. These
bounds do not depend on $s$ and $U$. The same
holds for the integrated density of states \eqref{eq:IDS} of normal
covers, finite or infinite.

\begin{maincor}[Density of states of normal covers]
  \label{cor:IDS}
  Under the hypotheses of \cref{thm:local-global}, for every normal
  covering $X\to G$,
  \begin{equation}
    \label{eq:IDS-window}
    \frac{k-i_+}{N}\ \le\ \mathcal N_X(\lambda)
    \qquad\text{and}\qquad
    \mathcal N_X(\lambda-0)\ \le\ \frac{k-1+i_-}{N},
  \end{equation}
  where, again, $\mathcal N_X(\lambda-0)=\lim_{x\uparrow\lambda}\mathcal N_X(x)$.
\end{maincor}

\begin{remark}
    The deck group need not be amenable; in particular, \cref{cor:IDS} applies to the universal cover, a tree. 
    If its hypotheses hold at both ends of a gap of $\spec H^\ab$, \cref{cor:IDS} gives the gap label of \cref{cor:gap-labels}. 
    But it also bounds the integrated density of states at energies inside the spectrum, where gap labeling \cite{Sun_cjm92}, \cite[Theorem~5.1]{AviBreSim_am20} gives no information; see \cref{fig:dumbbell-ids} for an example.
\end{remark}

\Cref{thm:local-global} follows the approach of Berkolaiko, Canzani,
Cox and Marzuola \cite{BerCanCoxMar_paa22}, who gave a local test for
global extrema of bands of periodic graphs. The main novelty is that
the scalar phases $e^{\mathrm i\alpha_e}$ are replaced by edge
unitaries that need not commute. In addition, placing phases on all edges
allows us to overcome the dimension restrictions of
\cite[Theorem~1.3]{BerCanCoxMar_paa22}, at the cost of genericity
assumptions.

The hypotheses of \cref{thm:local-global} cannot simply be dropped, as discussed in
\cref{sec:examples}, e. g.,
\cref{sec:ex-K4} gives non-generic data on $K_4$ with a local maximum
that is not global. Moreover, if every two distinct vertices of $G$ are
adjacent and the data are generic, all
hypotheses hold automatically at the ends of every gap of
$\spec H^\ab$; this is used in \cref{sec:proof-containment} to prove \cref{thm:containment} from \cref{thm:local-global}.

\subsection{Sum of squares and oscillation at a critical point}
\label{sec:intro-oscillation}

The proof of \cref{thm:local-global} splits into two parts: (i) we enrich the graph data $(q,h)$ with signed edge weights determined by a magnetic eigenpair to derive an identity for the quadratic form of $\lambda-H_U$, and (ii) we use an oscillation theorem to relate the signs of these weights to the Morse data.

\paragraph{Part (i):}
Again, fix $\alpha_{0}\in\mathbb{T}^{E}$ such that $\lambda=\lambda_k(\alpha_0)$ is a simple
eigenvalue of $H_{\alpha_0}$ with eigenvector $f$, and define
$A := \lbrace v\in G \mid f(v)\neq 0 \rbrace$ to be the support of $f$ with $Z=V\setminus A$. For $e=(v,w)\in\vec E$ define the \emph{signed weight} $\phi_e$ by
\begin{equation}
  \label{eq:intro-weights}
  \phi_e=h_e\,e^{\mathrm i\alpha_{0,e}}\,\overline{f_v}\,f_w .
\end{equation}
If $\lVert f\rVert=1$, then
\begin{equation}
  \label{eq:band-gradient}
  \frac{\partial\lambda_k}{\partial\alpha_e}(\alpha_0)
  =\Bigl\langle f,\frac{\partial H_\alpha}{\partial\alpha_e}
  \Big|_{\alpha=\alpha_0}f\Bigr\rangle
  =-2\operatorname{Im}\phi_e .
\end{equation}
We write $e\subseteq A$ if both ends of $e$ are in $A$. Since $\phi_e=0$
unless $e\subseteq A$, the point $\alpha_0$ is critical
for $\lambda_k$, see \cref{item:C-critical}, if and only if $\phi_e$ is real for every $e\subseteq A$.
If this is the case, we define
\begin{equation}
  \label{eq:intro-counts}
  \phi_\pm=\#\{e\in E:\ e\subseteq A,\ \pm \phi_e>0\},
\end{equation}
where loops and parallel edges count separately. The sign of $\phi_e$
does not depend on the direction of $e$, since
$\phi_{\bar e}=\overline{\phi_e}=\phi_e$.

\begin{proposition}[Sum of squares]
  \label{prop:SOS}
  Let $\alpha_0\in\T^E$, let $f\ne0$ satisfy $H_{\alpha_0}f=\lambda f$,
  and suppose that $\phi_e$ is real for every edge
  $e\subseteq A=\operatorname{supp}f$. Denote by $(\lambda-H_U)_A$ the
  block of $\lambda-H_U$ with rows and columns in $A$. Then for every
  Hilbert space $\mathcal H$, every $U\in\Ugp(\mathcal H)^E$ and every
  $\psi\in\mathcal H^A$,
  \begin{equation}
    \label{eq:sum-of-squares}
    \bigl\langle \psi,(\lambda-H_U)_A\,\psi\bigr\rangle
    =\sum_{e\subseteq A}\phi_e\,
    \Bigl\lVert e^{\mathrm i\alpha_{0,e}}\frac{\psi_v}{f_v}
    -U_e\frac{\psi_w}{f_w}\Bigr\rVert^2 ,
  \end{equation}
  where the sum runs over $e\in E$, and $e=(v,w)$ is either of its two
  directions.
  Consequently, if $\mathcal H=\C^s$, then $H_U$ has at most
  $s(\phi_-+|Z|)$ eigenvalues strictly above $\lambda$ and at most
  $s(\phi_++|Z|)$ eigenvalues strictly below $\lambda$.
\end{proposition}
\Cref{prop:SOS} is proved in \cref{sec:transform}. The signs of the coefficients in \eqref{eq:sum-of-squares} do not depend on $U$, which is how
information at the single point $\alpha_0$ controls every unitary lift. To obtain \cref{thm:local-global}, it remains to bound $\phi_\pm+|Z|$ in terms
of $k$ and $i_\pm$, which is the subject of oscillation theory:

\paragraph{Part (ii):}

The nodal--magnetic theorem of Berkolaiko and Colin de Verdi\`ere
\cite{Berkolaiko2013,CdV2013} concerns the points
$\alpha\in\{0,\pi\}^E$, where $H_\alpha$ is real and its eigenvectors
are without zeros: at such a critical point, the signs of the eigenvector
determine the Morse data of the band. For the problem at hand we need to extend the theorem to
all critical points, including those which are not gauge equivalent
to a point of $\{0,\pi\}^E$ and whose eigenvectors must necessarily vanish at
some vertices. Such critical points were studied by Alon, Berkolaiko and
Goresky \cite{ABG2025}, whose oscillation theorem we now restate.

\begin{mainthm}[Edge signs at a critical point {\cite{ABG2025}}]
  \label{thm:oscillation}
  Let $G$ be a finite connected graph, allowing loops and parallel
  edges, with generic data, let $\alpha_0$ satisfy conditions \ref{item:C-simple}--\ref{item:C-zeros} of
  \cref{thm:local-global}, and let $A$, $Z$ and $\phi_\pm$ be as above.
  Then
  \begin{equation}
    \label{eq:edge-count}
    \phi_++|Z|\ \le\ k-1+i_-
    \qquad\text{and}\qquad
    \phi_-+|Z|\ \le\ N-k+i_+ ,
  \end{equation}
  where, as in \cref{sec:intro-local-global}, $i_-=i_-(\alpha_0)$ and
  $i_+=i_+(\alpha_0)$ are the numbers of negative and positive eigenvalues
  of the Hessian of $\lambda_k$ at $\alpha_0$. Furthermore:
  \begin{enumerate}[label=(\alph*), ref=(\alph*)]
  \item \label{item:D-min} if $i_-=0$ (for example, at a local minimum), then
    $\phi_++|Z|=k-1$;
  \item \label{item:D-max} if $i_+=0$ (for example, at a local maximum), then
    $\phi_-+|Z|=N-k$;
  \item \label{item:D-no-zeros} if $|Z|=0$ ($f$ has no zeros), then $\phi_+=k-1+i_-$ and
    $\phi_-=N-k+i_+$.
  \end{enumerate}
\end{mainthm}

Part~\ref{item:D-no-zeros} is the nodal--magnetic theorem
\cite{Berkolaiko2013,CdV2013}. For trees, where $i_\pm=0$,
\cref{thm:oscillation} is due to Fiedler \cite[Theorem~(2,3)]{Fie_cmj75}.
In general, \cref{thm:oscillation} is a rearrangement of the oscillation theorem
\cite[Theorem~3.2]{ABG2025}, in the case
where the set $V_{ZZ}$ of zeros with no neighbor in the support is
empty. The theorem in \cite{ABG2025} is for simple graphs. For completeness, we
provide a direct proof in \cref{sec:edge-count}, which also allows loops
and parallel edges.

Together with \cref{prop:SOS}, the inequalities \eqref{eq:edge-count}
give \eqref{eq:local-global}. At a local maximum, the number of
eigenvalues of $H_U$ above $\lambda$ is at most $s(N-k)$, with equality
for $s=1$ and $U=e^{\mathrm i\alpha_0}$, and this is how a local maximum
becomes global.

\subsection{Outline}
The remainder of this manuscript proceeds as follows:
First, \Cref{sec:examples} provides a few illustrative examples which highlight the implications of the main results and the necessity of their hypotheses. Next, \cref{sec:preliminaries} collects the requisite preliminary material on vertex gauge transformations, maximal abelian covers and the abelian Floquet decomposition. Then, the proofs proceed in reverse order of the main theorems: \cref{sec:edge-signs} proves \cref{thm:oscillation}, \cref{sec:local-global} proves \cref{thm:local-global,cor:IDS}, and \cref{sec:proof-containment} deduces \cref{thm:containment,cor:gap-labels}. Finally, \cref{sec:proof-no-gaps} proves \cref{thm:no-gaps} by an explicit $2\times2$ unitary lift construction.

\section{Illustrative Examples}
\label{sec:examples}
In this section, we present a few simple examples to provide some intuition for our main results. Our first two examples focus on the sharpness of the hypothesis of \cref{thm:no-gaps} and the eigenvalue and IDS bounds of \cref{thm:local-global,cor:IDS}. Indeed, we begin with the proverbial fruit-fly of topological band theory, the SSH chain (\cref{sec:ex-SSH}), and show the known topological transition point breaks the  hypothesis of \cref{thm:no-gaps}. Our second example, the  dumbbell graph (\cref{sec:ex-dumbbell}), hosts a similar transition and also saturates the eigenvalue and IDS bounds of \cref{thm:local-global,cor:IDS}. The next two examples are on $K_4$ (\cref{sec:ex-K4}), and they show why the spectrum must be simple and the parameters must be generic in \cref{thm:local-global}. Moreover, \cref{sec:ex-smaller-cover} shows that the maximal abelian cover in \cref{thm:containment} cannot, in general, be replaced by a smaller abelian cover. 

\subsection{The SSH chain}
\label{sec:ex-SSH}

\begin{figure}[t]
  \centering
  \includegraphics[width=\textwidth]{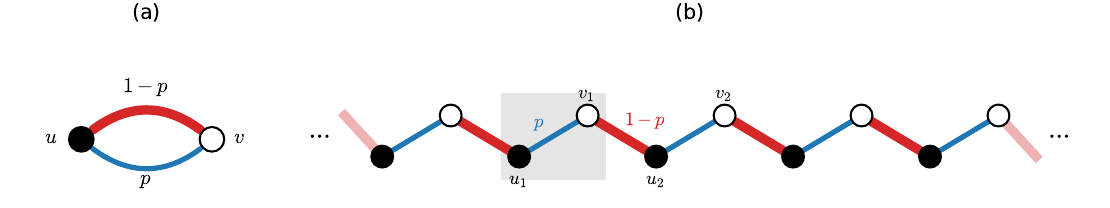}\\[2pt]
  \includegraphics[width=\textwidth]{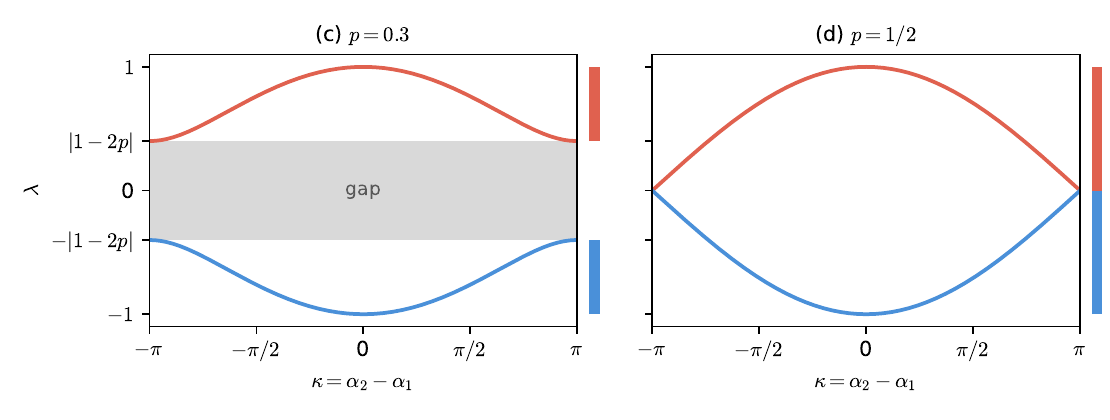}
  \caption{The SSH example, $p=0.3$. (a) The base graph; line width is
    proportional to the weight. (b) Its maximal abelian cover, the
    dimerized SSH chain, drawn as a zigzag; one fundamental domain is
    shaded. (c), (d) The upper band (red) and the lower band (blue) as
    functions of the flux $\kappa$ through the cycle, for $p=0.3$ and
    $p=\tfrac12$. The bars on the right mark $\spec P_w^\ab$; for
    $p=0.3$ the shaded strip is the gap, and for $p=\tfrac12$ it
    closes.}
  \label{fig:SSH}
\end{figure}

Let $G$ have two vertices joined by two parallel edges of weights $p$
and $1-p$, $p\in(0,1)$ (\cref{fig:SSH}(a)). Then $D_w\equiv1$, and
condition \eqref{eq:half-condition} holds only for $p=\tfrac12$. The
lift of the walk to $G^\ab$ (\cref{fig:SSH}(b)) is the
Su--Schrieffer--Heeger (SSH) model of a dimerized chain
\cite{SuSchHee_prl79}, the standard first example in the theory of
topological insulators \cite[Chapter~1]{Asboth_book}. Its spectrum is
$[-1,-\lvert1-2p\rvert]\cup[\lvert1-2p\rvert,1]$, with a gap around $0$
for $p\ne\tfrac12$ (\cref{fig:SSH}(c)). The gap closes at $p=\tfrac12$, as
\cref{thm:no-gaps} asserts; in the physics language, this is the
transition between the two topologically distinct phases $p>\tfrac12$
and $p<\tfrac12$.

\subsection{The dumbbell}
\label{sec:ex-dumbbell}

\begin{figure}[t]
  \centering
  \includegraphics[width=0.42\textwidth]{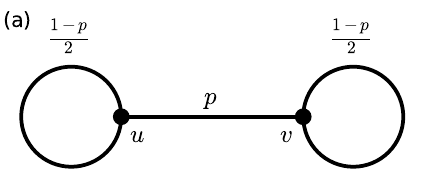}\\[12pt]
  \includegraphics[width=\textwidth]{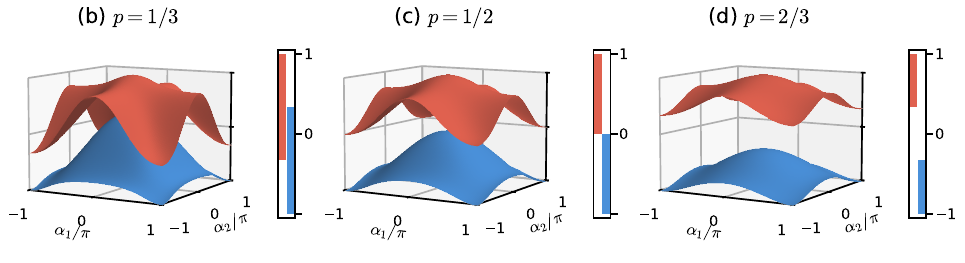}
  \caption{The dumbbell. (a) The base graph; each loop counts as two
    directed edges of weight $\frac{1-p}{2}$, so every vertex has weighted
    degree $1$. (b)--(d) The bands $\lambda_1$ (blue) and $\lambda_2$
    (red) of \eqref{eq:dumbbell-Floquet} over
    $(\alpha_1,\alpha_2)\in[-\pi,\pi]^2$. The strip beside each panel
    shows the two spectral bands $[2p-1,1]$ (red) and $[-1,1-2p]$ (blue)
    of \eqref{eq:dumbbell-spec}. The gap opens at $p=\tfrac12$.}
  \label{fig:dumbbell}
\end{figure}

Let $G$ have two vertices joined by a bridge of weight $p$, with a loop
of weight $\tfrac{1-p}{2}$ at each vertex, $p\in(0,1)$
(\cref{fig:dumbbell}(a)). Each loop counts as two directed edges, so
$D_w\equiv1$, and condition \eqref{eq:half-condition} holds if and only
if $p\le\tfrac12$. With phases $\alpha_1$, $\alpha_2$ on the loops, the
Floquet matrices are
\begin{equation}
  \label{eq:dumbbell-Floquet}
  P_w(\alpha_1,\alpha_2)=\begin{pmatrix}
    (1-p)\cos\alpha_1 & p\\
    p & (1-p)\cos\alpha_2
  \end{pmatrix}.
\end{equation}
The upper band is increasing in each of $(\cos\alpha_1,\cos\alpha_2)$,
so it ranges over $[2p-1,1]$, and conjugation by
$\operatorname{diag}(1,-1)$ maps $P_w(\alpha+(\pi,\pi))$ to
$-P_w(\alpha)$, so the lower band ranges over $[-1,1-2p]$. Hence
\begin{equation}
  \label{eq:dumbbell-spec}
  \spec P_w^\ab=[-1,\,1-2p]\cup[2p-1,\,1]
\end{equation}
(\cref{fig:dumbbell}(b)--(d)). The gap opens exactly when condition
\eqref{eq:half-condition} fails, so for this family the condition is
sharp. For unit weights, every directed edge has probability $\tfrac13$,
that is, $p=\tfrac13$. This case is covered by
\cite[Proposition~3.8]{HS99}, since $G$ is $3$-regular and the bridge is a
$1$-factor. Like the SSH chain, this example uses the multigraph setting of
\cref{thm:no-gaps}.

The dumbbell also illustrates \cref{thm:local-global} at a saddle point.
Since $D_w\equiv1$, the matrix \eqref{eq:dumbbell-Floquet} is $H_\alpha$
with $q=0$ and $h=w$. Its upper band $\lambda_2$ is increasing in
$\cos\alpha_1$ and in $\cos\alpha_2$, so it has a saddle point with
$i_-=i_+=1$ at $\alpha_1=0$, $\alpha_2=\pi$, where
\begin{equation}
  \label{eq:dumbbell-saddle}
  \lambda_2(0,\pi)=\sqrt{p^2+(1-p)^2} .
\end{equation}
This eigenvalue is simple and its eigenvector has no zeros, so
\cref{thm:local-global} applies without any genericity assumption
(\cref{rem:generic-where}). The left inequality in
\eqref{eq:local-global}, with $k=2$ and $i_+=1$, says that at most $s$ of
the $2s$ eigenvalues of every unitary lift lie above the value
\eqref{eq:dumbbell-saddle}. In particular, for $s=1$ we get
$\max\lambda_1\le\lambda_2(0,\pi)$ for all values of $p$, including when the
two bands overlap.

\begin{figure}[t]
  \centering
  \includegraphics[width=0.95\textwidth]{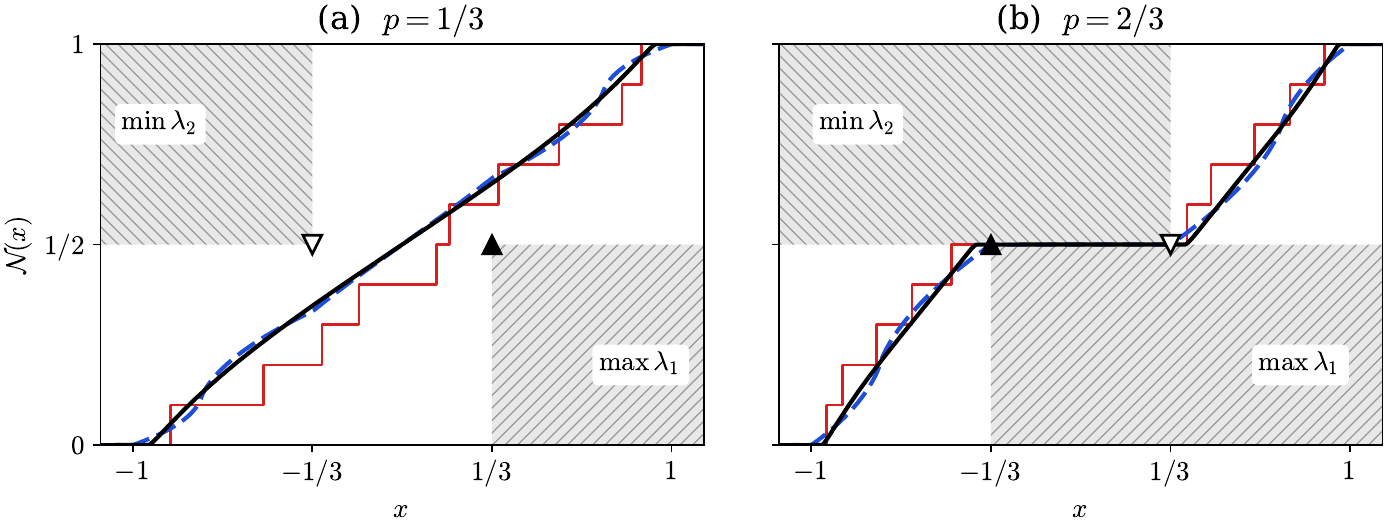}
  \caption{\Cref{cor:IDS} for the dumbbell. The integrated density of states
    of every normal cover and the normalized counting function of every
    unitary lift avoid the hatched regions, which are determined by
    $\max\lambda_1=1-2p$ (filled triangle) and $\min\lambda_2=2p-1$ (open
    triangle). The curves are the universal cover (solid, black), $G^\ab$
    (dashed, blue) and a random unitary lift with $s=5$ (staircase, red).
    (a) There is no gap, but the values of $\mathcal N$ are still restricted.
    (b) In the gap $(-\frac13,\frac13)$ the two bounds give
    $\mathcal N=\frac12$.}
  \label{fig:dumbbell-ids}
\end{figure}

Finally, the dumbbell illustrates \cref{cor:IDS} (\cref{fig:dumbbell-ids}).
The band $\lambda_1$ has the maximum $1-2p$ at $\alpha_1=\alpha_2=0$, and the
band $\lambda_2$ has the minimum $2p-1$ at $\alpha_1=\alpha_2=\pi$. At both
points the eigenvalue is simple and its eigenvector has no zeros. Since $i_+=0$
at the maximum and $i_-=0$ at the minimum, \eqref{eq:IDS-window} gives
\begin{equation}
  \label{eq:dumbbell-IDS}
  \mathcal N_X(x)\ge\tfrac12\quad\text{for } x\ge1-2p
  \qquad\text{and}\qquad
  \mathcal N_X(x)\le\tfrac12\quad\text{for } x<2p-1
\end{equation}
for every normal covering $X\to G$. By \eqref{eq:counting-window}, the same
holds for $\mathcal N_U$. If $p>\frac12$, the two bounds together give the
value $\frac12$ in the gap, as in \cref{cor:gap-labels}. If $p<\frac12$, there
is no gap, but the bounds still restrict the integrated density of states
inside the spectrum.

\subsection{A local maximum that is not global}
\label{sec:ex-K4}

\begin{figure}[t]
  \centering
  \raisebox{0.15\textwidth}{\includegraphics[width=0.33\textwidth]{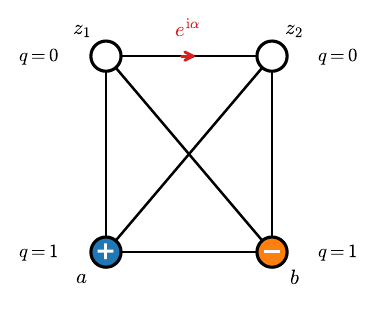}}\hfill
  \includegraphics[width=0.58\textwidth]{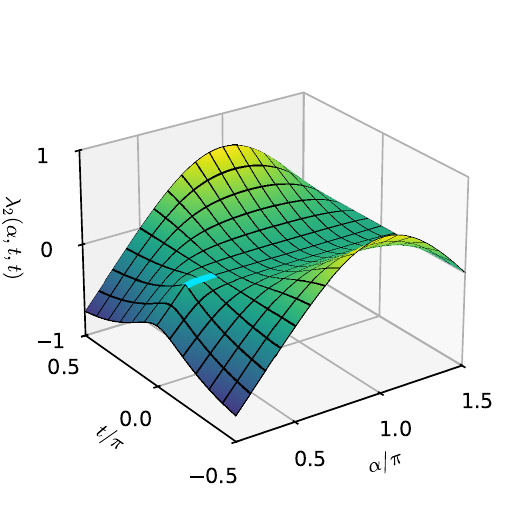}
  \caption{Left: $K_4$ with unit weights and potential $q$; the
    eigenvector $f$ vanishes at $z_1,z_2$ (open circles), and the flux
    $\alpha$ sits on the edge $z_1z_2$. Right: the band
    $\lambda_2(\alpha,t,t)$, with wire mesh of spacing $\pi/12$. For
    $\alpha>\pi/3$ the line $t=0$ lies in $\mathcal C$, where $\lambda_2\equiv0$, and its
    cyan part $\pi/3<\alpha<\pi/2$ consists of local maxima.}
  \label{fig:K4}
\end{figure}

This example shows that \cref{thm:local-global} fails without some
assumption on the data, already for $s=1$. Let $G=K_4$ with the data of
\cref{fig:K4} (left). After a gauge that removes the phases on the
three edges at $a$, the matrices \eqref{eq:H-theta} become, in the
order $(z_1,z_2,a,b)$,
\begin{equation}
  \label{eq:K4-H}
  H(\alpha,\beta,\gamma)=
  \begin{pmatrix}
    0 & e^{\mathrm i\alpha} & 1 & e^{\mathrm i\beta}\\
    e^{-\mathrm i\alpha} & 0 & 1 & e^{\mathrm i\gamma}\\
    1 & 1 & 1 & 1\\
    e^{-\mathrm i\beta} & e^{-\mathrm i\gamma} & 1 & 1
  \end{pmatrix},
  \qquad(\alpha,\beta,\gamma)\in\T^3 .
\end{equation}
For every $\alpha$, the real vector $f=(0,0,1,-1)$ satisfies
$H(\alpha,0,0)f=0$, and for $\cos\alpha<\tfrac12$ exactly one other
eigenvalue is negative. So on the arc
\begin{equation}
  \label{eq:K4-arc}
  \mathcal C=\{(\alpha,0,0):\ \pi/3<\alpha<5\pi/3\}
\end{equation}
the eigenvalue $0$ is $\lambda_2$, it is simple, and every point of
$\mathcal C$ is a critical point of $\lambda_2$. For
$\pi/3<\alpha<\pi/2$ these points are non-strict local maxima
(\cref{fig:K4}, right): the transverse Hessian of $\lambda_2$ along
$\mathcal C$ is explicit and negative definite there, and Morse--Bott
theory applies \cite{Bot_am54,BanHur_em04}. They are not global, since
$\lambda_2(\pi,\pi,\pi)=1$. The data are not generic in the sense of
\cref{def:generic}: the eigenvector $f$ vanishes at $z_1$ and $z_2$,
and each of them has only two neighbors in $\operatorname{supp}f$, so
condition \ref{item:G-linkage} fails.

A local maximum at a multiple eigenvalue need not be global either. Let
$G=K_4$ with $q=0$ and $h=1$, and let $\alpha_0$ have the phases $\frac\pi2$
along a directed triangle and $0$ on the other three edges. Then
$H_{\alpha_0}^2=3I$, so
$\lambda_1(\alpha_0)=\lambda_2(\alpha_0)=-\sqrt3$. To first order, a change of
the fluxes acts on this eigenspace by a traceless Hermitian $2\times2$ matrix,
which is nonzero for every nonzero change of the fluxes. Therefore the
eigenvalue splits, $\lambda_1$ decreases in every direction, and $\alpha_0$ is
a strict local maximum of $\lambda_1$ up to the vertex gauge. It is not global,
since $\lambda_1(0)=-1$. This picture is stable under small changes of the
data, so it also occurs for generic data.

\subsection{Maximality of the cover cannot be dropped}
\label{sec:ex-smaller-cover}

The cover $G^\ab$ in \cref{thm:containment} has a phase for every edge outside
a spanning tree. One may ask whether the theorem holds for smaller abelian
covers as well: if only the edges of a set $F$ carry phases, is the spectrum of
every unitary lift with $U_e=I$ for $e\notin F$ contained in the spectrum of
the corresponding abelian cover? The following example shows that it is not.

Let $G$ be the graph with $8$ vertices and $20$ edges, with $q=0$ and $h=1$,
whose magnetic matrix with phases $z_1,\dots,z_5$, where $z_j = e^{\mathrm i \alpha_j}$, on five of the edges is
\begin{equation}
  \label{eq:smaller-cover-H}
H(z)=
\begin{pmatrix}
0&0&0&\bar z_1&\bar z_2&1+\bar z_3&1+\bar z_4&1+\bar z_5\\
0&0&0&1&0&1&0&1\\
0&0&0&0&1&0&1&1\\
z_1&1&0&0&0&1&0&1\\
z_2&0&1&0&0&0&1&1\\
1+z_3&1&0&1&0&0&0&1\\
1+z_4&0&1&0&1&0&0&1\\
1+z_5&1&1&1&1&1&1&0
\end{pmatrix},
\qquad z\in\mathbb T^5 .
\end{equation}
The union of the spectra of $H(z)$ is the spectrum of an abelian cover of $G$
with deck group $\mathbb Z^5$. Since $\beta=20-8+1=13$, this cover is not
maximal. To see that zero lies in a gap, write \eqref{eq:smaller-cover-H} in block form
\[
H(z)=\begin{pmatrix}0&B^*\\B&D\end{pmatrix},
\]
where the columns of $B$ are
\[
\begin{aligned}
b_1&=(z_1,z_2,1+z_3,1+z_4,1+z_5)^T,\\
b_2&=(1,0,1,0,1)^T,\qquad
b_3=(0,1,0,1,1)^T.
\end{aligned}
\]
These columns are linearly independent. Indeed, dependence would
imply $z_1=1+z_3$, $z_2=1+z_4$ and $z_5=z_1+z_2-1$.
Since all the $z_j$ have modulus one, the first two equalities force
$z_1,z_2\in\{e^{i\pi/3},e^{-i\pi/3}\}$. The last equality then
implies $|z_5|\in\{0,\sqrt3\}$, a contradiction.

For $y\perp b_2,b_3$, write
$y=(u,v,-u-t,-v-t,t)^T$. A direct computation gives
\[
y^*Dy=-2\left(\left|u+\frac t2\right|^2
+\left|v+\frac t2\right|^2+\frac32|t|^2\right).
\]
If $H(z)(x,y)^T=0$, then $B^*y=0$ and $y^*Dy=0$.
Hence $y=0$, and $Bx=0$ implies $x=0$.
By compactness of the Floquet torus and continuity of the eigenvalues, we conclude there is an open gap at zero.

Now replace each $z_j$ by the unitary matrix $U_j$, where $2U_1,\dots,2U_5$ are,
respectively,
\begin{equation}
  \label{eq:smaller-cover-U}
\begin{gathered}
\begin{pmatrix}1-\mathrm i&-1-\mathrm i\\1-\mathrm i&1+\mathrm i\end{pmatrix},\quad
\begin{pmatrix}1+\mathrm i&1-\mathrm i\\-1-\mathrm i&1-\mathrm i\end{pmatrix},\quad
\begin{pmatrix}-1-\mathrm i&-1-\mathrm i\\1-\mathrm i&-1+\mathrm i\end{pmatrix},\\
\begin{pmatrix}-1+\mathrm i&1-\mathrm i\\-1-\mathrm i&-1-\mathrm i\end{pmatrix},\quad
\begin{pmatrix}0&-2\mathrm i\\-2\mathrm i&0\end{pmatrix}.
\end{gathered}
\end{equation}
The resulting unitary lift has the eigenvalue $0$: it annihilates the vector
with the first three blocks $(-\mathrm i,1)^T$, $(1+\mathrm i,0)^T$ and $(-1+\mathrm i,0)^T$, and all
other blocks zero. Thus the lift has spectrum outside that of the cover. By
\cref{thm:containment}, $0$ belongs to the spectrum of $G^\ab$, so there the
phases on the other edges are needed.

\subsection{Summary}
The preceding examples illustrate the role of the hypotheses in our main results.
\begin{enumerate}
  \item The hypothesis of \cref{thm:no-gaps} is sharp. Vertices of degree one
    violate \eqref{eq:half-condition} and can produce spectral gaps
    \cite[Example~2.9]{HS04}, \cite[Introduction and Section~5]{FLP}.
    Even for graphs of minimum degree two, the SSH chain and the dumbbell
    have a gap whenever \eqref{eq:half-condition} fails.

  \item The bounds in \cref{thm:local-global,cor:IDS} provide information
    even when spectral bands overlap, as illustrated by the dumbbell.

    \item The second example on $K_4$ gives a conical crossing at
    which the lower band has a local maximum that is not global.
    If every two distinct vertices of $G$ are adjacent, a local
    maximum of $\lambda_k$ with a gap above it must occur at a
    simple eigenvalue (\cref{lem:simple-semi-gapped}).

  \item Genericity is needed only when the eigenvector has zeros
    (\cref{rem:generic-where}). The first example on $K_4$ shows that
    conditions \ref{item:C-simple}--\ref{item:C-zeros} alone do not suffice
    for \cref{thm:local-global}.

  \item Condition~\ref{item:C-zeros} cannot be dropped either. If the
    subgraph induced by the zeros of $f$ with no neighbor in
    $\operatorname{supp}f$ contains a cycle, varying the flux through
    this cycle leaves $f$ unchanged but can move another eigenvalue
    across $\lambda$.

  \item Maximality of the abelian cover in \cref{thm:containment} is
    essential, even when the unitary operators are restricted to the
    edges carrying magnetic phases of the smaller cover
    (\cref{sec:ex-smaller-cover}).
\end{enumerate}

\section{Setup}
\label{sec:preliminaries}

This section collects what all the proofs use. The proofs then follow
the order of logical dependence: \cref{thm:oscillation}
(\cref{sec:edge-signs}), \cref{thm:local-global} and \cref{cor:IDS}
(\cref{sec:local-global}), \cref{thm:containment} and
\cref{cor:gap-labels} (\cref{sec:proof-containment}), and \cref{thm:no-gaps}
(\cref{sec:proof-no-gaps}).

\subsection{The vertex gauge}
\label{sec:gauge}

For $\theta\in\T^V$ let $e^{\mathrm i\theta}$ denote the diagonal matrix
$\operatorname{diag}(e^{\mathrm i\theta_v})$, and let $d$ be the
coboundary operator,
\begin{equation}
  \label{eq:coboundary}
  (d\theta)_e=\theta_{t(e)}-\theta_{o(e)},\qquad e\in\vec E .
\end{equation}
Then
\begin{equation}
  \label{eq:gauge}
  H_{\alpha+d\theta}=e^{-\mathrm i\theta}H_\alpha e^{\mathrm i\theta} .
\end{equation}
Hence the bands are invariant under $\alpha\mapsto\alpha+d\theta$, and
this \emph{vertex gauge} maps local extrema to local extrema.

For unitary lifts, the gauge can take values in $\Ugp(\mathcal H)$. Let
$W_v\in\Ugp(\mathcal H)$, $v\in V$, and $W=\operatorname{diag}(W_v)$. Then
\begin{equation}
  \label{eq:gauge-unitary}
  W^*H_UW=H_{U'},\qquad U'_e=W_{o(e)}^*\,U_e\,W_{t(e)} ,
\end{equation}
and \eqref{eq:gauge} is the case $\mathcal H=\C$,
$W_v=e^{\mathrm i\theta_v}$. Let $T$ be a spanning tree of $G$. The edge
unitaries on $T$ can be made equal to the identity operator $I$ on
$\mathcal H$ by such a gauge: choose a root, put $W=I$ there, and determine
$W$ at the other vertices from $W_{t(e)}=U_e^*W_{o(e)}$ along the edges $e$
of $T$ directed away from the root. For $\mathcal H=\C$ this means that the
phases on $T$ can be made equal to zero.

\subsection{The maximal abelian cover}
\label{sec:maxab}

\begin{figure}[t]
  \centering
  \includegraphics[width=0.92\textwidth]{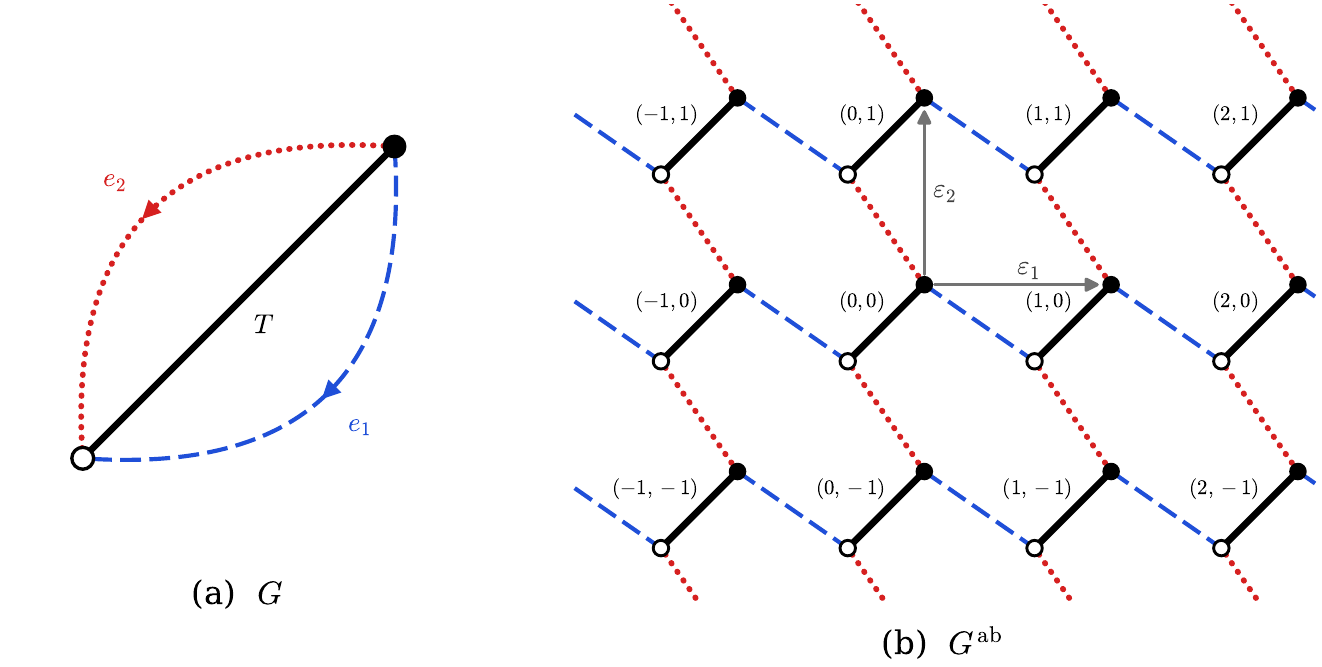}
  \caption{The construction of the maximal abelian cover. (a) The graph
    $G$ with two vertices and three parallel edges; the spanning tree $T$
    is the middle edge (thick solid, black), and $\beta=2$. (b) The cover
    $G^\ab$ is the hexagonal lattice, drawn with the shifts $\varepsilon_1$
    and $\varepsilon_2$ as the standard unit vectors. The copies of $T$ are
    labeled by $n\in\mathbb Z^2$. The lifts of $e_1$ (dashed, blue) lead
    from the copy $n$ to the copy $n+\varepsilon_1$, and the lifts of $e_2$
    (dotted, red) to the copy $n+\varepsilon_2$.}
  \label{fig:maxab}
\end{figure}

The maximal abelian cover $G^\ab$ can be constructed as follows
(\cref{fig:maxab}). Choose a spanning tree $T$ of $G$. There are
$\beta=|E|-|V|+1$ edges outside $T$; choose a direction on each of them
and denote the resulting directed edges by $e_1,\dots,e_\beta$. Take a
copy of $T$ for every $n\in\mathbb Z^\beta$, so that the vertices of
$G^\ab$ are the pairs $(v,n)\in V\times\mathbb Z^\beta$. For every $n$ and
$j$, join $o(e_j)$ in the copy $n$ to $t(e_j)$ in the copy
$n+\varepsilon_j$, where $\varepsilon_j$ is the $j$-th unit vector of
$\mathbb Z^\beta$.

This graph is connected, the map $\pi(v,n)=v$ is a covering, and its deck
group is $\mathbb Z^\beta$, acting by shifts of $n$. An abelian cover of $G$
with deck group $\mathbb Z^\beta$ is the maximal abelian cover $G^\ab$
\cite[Theorem~6.8]{Sunada_TopologicalCrystallography}.

\subsection{The abelian Floquet decomposition}
\label{sec:floquet}

The lift of the data $(q,h)$ to $G^\ab$ is the bounded self-adjoint
operator $H^\ab$ on $\ell^2\bigl(V(G^\ab)\bigr)$ given by
\begin{equation}
  \label{eq:Hab}
  (H^\ab f)(u)=q_{\pi(u)}\,f(u)+\sum_{o(e)=u}h_{\pi(e)}\,f\bigl(t(e)\bigr),
\end{equation}
where the sum runs over the directed edges $e$ of $G^\ab$ with origin $u$,
and $\pi(e)$ is the edge of $G$ under $e$. With the vertices of $G^\ab$
written as $(v,n)$, the Fourier transform in $n\in\mathbb Z^\beta$
\cite[Sec.~4.2.1]{BerKuc_graphs} turns the shift
$n\mapsto n+\varepsilon_j$ along the lifts of $e_j$ into the factor
$e^{\mathrm i\kappa_j}$, $\kappa\in\T^\beta$. So it turns $H^\ab$ into the
multiplication by the magnetic matrix $H_{\alpha(\kappa)}$, defined by
\eqref{eq:H-U} and \eqref{eq:H-theta}, where the phases
$\alpha(\kappa)$ are zero on $T$ and $\alpha(\kappa)_{e_j}=\kappa_j$. The
eigenvalues of $H_{\alpha(\kappa)}$ are continuous in $\kappa$, and
$\T^\beta$ is compact, so $\spec H^\ab$ is the union of the spectra of
$H_{\alpha(\kappa)}$, $\kappa\in\T^\beta$. By \cref{sec:gauge}, every
$\alpha\in\T^E$ is equivalent to one of the $\alpha(\kappa)$ by a vertex
gauge, the one that makes the phases on $T$ equal to zero. This proves
\eqref{eq:Floquet}. The representation of $H^\ab$ by the matrices
$H_{\alpha(\kappa)}$ is the \emph{abelian Floquet decomposition}
\cite[Chapter~4]{BerKuc_graphs}, \cite[\S~9.7]{Sunada_TopologicalCrystallography}.

\section{Edge signs at a critical point: proof of \texorpdfstring{\cref{thm:oscillation}}{Theorem D}}
\label{sec:edge-signs}

In this section $G$ is a finite connected graph, possibly with loops and
parallel edges.

\subsection{The critical-point gauge}
\label{sec:critical-gauge}

Let $\alpha_0$ be a critical point of $\lambda_k$ such that
$\lambda=\lambda_k(\alpha_0)$ is a simple eigenvalue of $H_{\alpha_0}$,
with eigenvector $f$. Denote the support and the set of zeros of $f$ by
\begin{equation}
  \label{eq:support-zeros}
  A=\{v\in V:\ f_v\ne0\},\qquad Z=V\setminus A .
\end{equation}

Since $\alpha_0$ is critical, \eqref{eq:band-gradient} shows that
$\phi_e$ is real for every edge $e\subseteq A$. Choose the vertex gauge $\theta_v=\arg f_v$ for $v\in A$ and $\theta_v=0$ for
$v\in Z$. By \eqref{eq:gauge}, it replaces $f_v$ by
$e^{-\mathrm i\theta_v}f_v=\lvert f_v\rvert$ and $\alpha_{0,e}$ by
$\alpha_{0,e}+\theta_w-\theta_v$, and for an edge $e=(v,w)\subseteq A$ we
have
\begin{equation}
  \label{eq:weight-gauge}
  \phi_e=h_e\,e^{\mathrm i\alpha_{0,e}}\,\overline{f_v}\,f_w
  =h_e\,\lvert f_v\rvert\,\lvert f_w\rvert\,
  e^{\mathrm i(\alpha_{0,e}+\theta_w-\theta_v)} .
\end{equation}
Since $\phi_e$ is real, the last factor is $\pm1$. Thus, without loss of
generality, we assume that
\begin{equation}
  \label{eq:real-signing}
  f_v>0\ \ (v\in A),\qquad
  e^{\mathrm i\alpha_{0,e}}=\sigma_e\in\{\pm1\}
  \quad\text{for every edge } e\subseteq A,
\end{equation}
and the signed weights are
\begin{equation}
  \label{eq:weights}
  \phi_e=\sigma_eh_ef_vf_w\neq0,\qquad e=(v,w)\subseteq A.
\end{equation}
The signed weights are gauge invariant, so their signs do not depend on this
choice.

\subsection{Genericity}
\label{sec:generic}

Let $\alpha_0$, $\lambda$, $f$, $A$ and $Z$ be as in
\cref{sec:critical-gauge}.
At a vertex $z\in Z$, the eigenvalue equation reads
\begin{equation}
  \label{eq:linkage}
  \sum_{e}h_e\,e^{\mathrm i\alpha_{0,e}}\,f_{t(e)}=0,
\end{equation}
the sum running over $e\in\vec E$ with $o(e)=z$ and
$t(e)\in A$. Geometrically, the terms of \eqref{eq:linkage} are
the sides of a closed polygon in the plane.

\begin{definition}
  \label{def:generic}
  The data $(q,h)$ are \emph{generic at $\alpha_0$} if
  \begin{enumerate}[label=(G\arabic*), ref=(G\arabic*)]
    \item \label{item:G-simple} $\lambda$ is a simple eigenvalue of
      the principal submatrix $(H_{\alpha_0})_A$, and
    \item \label{item:G-linkage} for every $z\in Z$ with a neighbor
      in $A$, the terms of \eqref{eq:linkage} do not all lie on one line
      through $0$.
  \end{enumerate}
  The data are \emph{generic} if they are generic at every critical
  point of every band at which the eigenvalue is simple.
\end{definition}

If $f$ has no zeros, \ref{item:G-simple} is the simplicity of $\lambda$ and \ref{item:G-linkage} is
empty, so genericity is a condition only at critical points where the
eigenvector vanishes somewhere. A polygon with two sides lies on a
line, so \ref{item:G-linkage} implies that every $z\in Z$ adjacent to $A$ has at least
three edges (counted with multiplicity) leading to $A$. In the example of \cref{sec:ex-K4},
\ref{item:G-linkage} fails.

On a simple graph, \ref{item:G-simple} and \ref{item:G-linkage} follow from the genericity assumption
\cite[Assumption~2.2]{ABG2025}; for \ref{item:G-linkage}, see \cite[Lemma~4.5]{ABG2025}.
That assumption was shown to hold for a dense set of data on \emph{simple}
graphs in \cite[Proposition~2.3]{ABG2025}. We give a direct proof for our
weaker conditions \ref{item:G-simple} and \ref{item:G-linkage}, but for graphs that may have loops and
parallel edges.

\begin{lemma}[Generic data are dense]
  \label{lem:generic-dense}
  Let $G$ be a finite connected graph, possibly with loops and parallel
  edges. The set of data $(q,h)\in\R^V\times(0,\infty)^E$ that are not
  generic has measure zero. In particular, generic data are dense.
\end{lemma}

\begin{proof}
  Suppose that the data are not generic at a critical point $\alpha_0$,
  where $\lambda$ is a simple eigenvalue with eigenvector $f$. After the
  gauge \eqref{eq:real-signing}, the matrix $(H_{\alpha_0})_A$ is the
  real symmetric matrix $H^\sigma_A$ with the entries
  \begin{equation}
    \label{eq:signed-matrix}
    (H^\sigma_A)_{vw}=q_v\delta_{vw}
    +\sum_{e\in\vec E:\ o(e)=v,\ t(e)=w}\sigma_eh_e,
    \qquad v,w\in A,
  \end{equation}
  where $\sigma_e=\pm1$. Parallel edges add up, possibly with different
  signs, and a loop $e$ at $v$ contributes $2\sigma_eh_e$ to the diagonal,
  since both of its directions are in the sum. The entries depend only on
  $q_v$, $v\in A$, and on $h_e$, $e\subseteq A$, and $H^\sigma_A$ has the
  eigenvector $f_A$ with positive entries. There are finitely many
  choices of $A$ and $\sigma$, so we may fix them.

  If \ref{item:G-simple} fails, then $H^\sigma_A$ has a multiple eigenvalue, so the
  discriminant of its characteristic polynomial vanishes. This
  discriminant is a polynomial in $(q,h)$. It is not identically zero,
  because at $h=0$ the eigenvalues are the numbers $q_v$, $v\in A$, which
  can be chosen distinct. So \ref{item:G-simple} fails only on a set of measure zero.

  If \ref{item:G-simple} holds and \ref{item:G-linkage} fails, then for some $z\in V\setminus A$ with a
  neighbor in $A$ the terms of \eqref{eq:linkage} lie on one line through
  $0$, so there are signs $\tau_e=\pm1$ such that
  \begin{equation}
    \label{eq:signed-linkage}
    \sum_{o(e)=z,\ t(e)\in A}\tau_e\,h_e\,f_{t(e)}=0 .
  \end{equation}
  Fix $z$, $\tau$ and the data that enter $H^\sigma_A$. By
  \ref{item:G-simple} and the orthogonality of eigenvectors, $f_A$ is, up to
  a factor, the unique eigenvector of $H^\sigma_A$ with positive entries.
  Therefore \eqref{eq:signed-linkage} is a nontrivial linear equation for
  the coefficients $h_e$ of the edges between $z$ and $A$. These
  coefficients do not enter $H^\sigma_A$, so they vary independently of
  $f_A$, and the solutions form a set of measure zero. By Fubini's
  theorem, \ref{item:G-linkage} fails only on a set of measure zero.
\end{proof}

\subsection{Counting the edge signs}
\label{sec:edge-count}

\begin{figure}[t]
  \centering
  \includegraphics{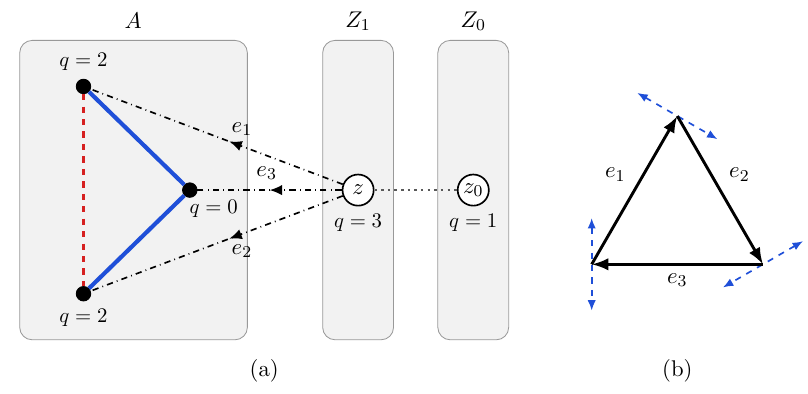}
  \caption{An example for \cref{prop:count}, with $h_e=1$ for every edge and
    $\lambda=2$. (a) The eigenvector $f$ is equal to $1$ on $A$ (filled
    circles) and to $0$ on $Z_1$ and $Z_0$ (open circles). The edges inside
    $A$ have $\phi_e>0$ (solid, blue) or $\phi_e<0$ (dashed, red). The phases
    are $\pi$ on the dashed edge, $\frac\pi3,-\frac\pi3,\pi$ on $e_1,e_2,e_3$,
    and $0$ on the other edges. (b) The terms of \eqref{eq:linkage} at $z$ form a closed polygon.
    A change of one phase moves the end of the corresponding side in the
    direction perpendicular to it (dashed arrows). These directions span the
    plane, so the map $B_1$ is onto.}
  \label{fig:zeros}
\end{figure}

Let $\alpha_0$ be a critical point of $\lambda_k$ such that
$\lambda=\lambda_k(\alpha_0)$ is a simple eigenvalue of $H_{\alpha_0}$ with
eigenvector $f$, and let $A$ and $Z$ be the support and the set of zeros of
$f$, as in \eqref{eq:support-zeros}. We divide the zeros into those without
and those with a neighbor in $A$,
\begin{equation}
  \label{eq:zeros-split}
  Z_0=\{z\in Z:\ z\text{ has no neighbor in }A\},\qquad
  Z_1=Z\setminus Z_0 ,
\end{equation}
see \cref{fig:zeros}(a).

\begin{proposition}
  \label{prop:count}
  Let the data be generic at $\alpha_0$, and suppose that $\lambda$ is
  not an eigenvalue of $(H_{\alpha_0})_{Z_0}$, the principal submatrix on
  $Z_0$; let $k_0$ be the number of its eigenvalues below $\lambda$. Let $j$ be
  the number of eigenvalues of $H_{\alpha_0}$ below $\lambda$ minus the same
  number for its principal submatrix on $A\cup Z_0$. Then $0\le j\le|Z_1|$, and
  \begin{align}
    \label{eq:count-neg}
    k-1+i_-&=\phi_++|Z_1|+k_0+\bigl(|Z_1|-j\bigr),\\
    \label{eq:count-pos}
    N-k+i_+&=\phi_-+|Z_1|+\bigl(|Z_0|-k_0\bigr)+j .
  \end{align}
  If $i_+=0$ then $j=0$, and if $i_-=0$ then $j=|Z_1|$.
\end{proposition}

\begin{remark}
  \label{rem:generic-where}
  If $Z=\emptyset$, then $j=0$, and \eqref{eq:count-neg} and
  \eqref{eq:count-pos} say that the nodal surplus $\phi_+-(k-1)$ equals $i_-$
  and that $i_-+i_+=\beta$. This is the nodal--magnetic theorem
  \cite{Berkolaiko2013,CdV2013}, extended to multiple eigenvalues in
  \cite[Theorem~1.1]{BerBroGor_prep25}, and it requires no genericity:
  \ref{item:G-simple} is then the simplicity of $\lambda$, and
  \ref{item:G-linkage} is empty. For $Z\ne\emptyset$, the role
  of the zeros of $f$ and of \ref{item:G-linkage} is as in \cite{ABG2025}. The
  idea of computing the index of one form, in the phases and the vectors
  together, in two ways goes back to \cite[Section~5]{Berkolaiko2013}; see
  also \cite[Lemma~3.7]{BerCanCoxMar_paa22}.
\end{remark}

\begin{proof}[Proof of \cref{prop:count}]
  We will compute the index of one real quadratic form in two ways.
  Normalize $\lVert f\rVert=1$, write $H=H_{\alpha_0}$, and,
  following \cite{BerCanCoxMar_paa22}, consider the derivative of $H_\alpha f$ at $\alpha_0$ in the direction $a\in\R^E$,
  \begin{equation}
    \label{eq:B-def}
    (Ba)_v=\frac{d}{dt}\Big|_{t=0}\bigl(H_{\alpha_0+ta}f\bigr)(v)
    =\mathrm i\sum_{o(e)=v}a_e\,h_e\,e^{\mathrm i\alpha_{0,e}}f_{t(e)},
    \qquad a_{\bar e}=-a_e .
  \end{equation}
  Since $\alpha_0$ is critical, the first equality in
  \eqref{eq:band-gradient} gives
  \begin{equation}
    \label{eq:B-critical}
    \langle f,Ba\rangle
    =\frac{d}{dt}\Big|_{t=0}\bigl\langle f,H_{\alpha_0+ta}f\bigr\rangle
    =\frac{d}{dt}\Big|_{t=0}\lambda_k(\alpha_0+ta)=0
  \end{equation}
  for every $a\in\R^E$.

  Consider the function
  \begin{equation}
    \label{eq:F-def}
    F(a,y)=\bigl\langle f+y,(H_{\alpha_0+a}-\lambda)(f+y)\bigr\rangle,
    \qquad a\in\R^E,\quad y\in\C^V .
  \end{equation}
  At $(a,y)=(0,0)$ its value is zero, and so are its first derivatives,
  because of $(H-\lambda)f=0$ and \eqref{eq:B-critical}. Define the quadratic
  form $Q$ on $\R^E\oplus\C^V$ as the second order Taylor term of $F$ at
  $(0,0)$,
  \begin{equation}
    \label{eq:Q-def}
    Q(a,y)=\langle y,(H-\lambda)y\rangle
    +2\operatorname{Re}\langle y,Ba\rangle
    -\sum_{e\subseteq A}\phi_e\,a_e^2 .
  \end{equation}
  The last term comes from $\langle f,H_{\alpha_0+a}f\rangle
  =\sum_vq_v\lvert f_v\rvert^2+2\sum_{e\subseteq A}\phi_e\cos a_e$.
  We consider $\C^V$ as a real space, so a Hermitian form on it is
  counted with twice its number of negative and positive eigenvalues.

  \emph{First computation.} By \eqref{eq:B-critical}, $Ba$ is orthogonal to
  $f$, and therefore it is in the range of $H-\lambda$. Denote by $(H-\lambda)^+$ the pseudoinverse and complete the
  square by substituting $y=y'-(H-\lambda)^+Ba$. We get
  \begin{align}
    \nonumber
    Q&=\langle y',(H-\lambda)y'\rangle
    -\bigl\langle Ba,(H-\lambda)^+Ba\bigr\rangle
    -\sum_{e\subseteq A}\phi_e\,a_e^2\\
    \label{eq:Q-first}
    &=\langle y',(H-\lambda)y'\rangle
    +\tfrac12\operatorname{Hess}\lambda_k(a,a),
  \end{align}
  where the last step is the formula for the second derivative of a simple
  eigenvalue, see \cite[Lemma~2.3]{BerCanCoxMar_paa22} or
  \cite[Ch.~II, eq.~(2.36)]{Kato_perturbation}. In the terminology of
  \cite{BerCanCoxMar_paa22}, $\frac12\operatorname{Hess}\lambda_k$ is a
  generalized Schur complement of $H-\lambda$ in $Q$. We conclude that $Q$ has
  $2(k-1)+i_-$ negative and $2(N-k)+i_+$ positive eigenvalues.

  \emph{Second computation.} In the first computation we eliminated $y$. Now
  we choose the variables so that $Q$ splits into a sum over $A$, $Z_0$ and
  $Z_1$. We use the gauge
  \eqref{eq:real-signing}, in which $f_A>0$ and $H_A$ is real.

  A gauge transformation changes both the phases and the vector: by
  \eqref{eq:gauge}, the function $F$ does not change if we replace $a$ by $a+d\theta$ and $f+y$ by
  $e^{-\mathrm i\theta}(f+y)$. To the first order in $\theta$ and $y$, we
  have $e^{-\mathrm i\theta}(f+y)=f+(y-\mathrm i\theta f)$, where
  $(\theta f)_v=\theta_vf_v$. Since the first derivatives of $F$
  vanish at $(0,0)$, the higher order terms do not contribute to $Q$, and we
  get
  \begin{equation}
    \label{eq:Q-gauge}
    Q(a+d\theta,\;y-\mathrm i\theta f)=Q(a,y)
    \qquad\text{for every }\theta\in\R^V .
  \end{equation}
  We use this to make $y$ real on $A$. With respect to the decomposition
  $\C^V=\C^A\oplus\C^{Z_1}\oplus\C^{Z_0}$, we change the variables by
  \begin{equation}
    \label{eq:Q-coordinates}
    a=a'-d\theta,\qquad
    y=\begin{pmatrix} x+\mathrm i\,\theta f\\ y_1\\ y_0 \end{pmatrix},\qquad
    a'\in\R^E,\quad x,\theta\in\R^A,\quad y_1\in\C^{Z_1},\quad y_0\in\C^{Z_0},
  \end{equation}
  where $\theta$ is extended by zero to $Z$. This linear change is
  invertible, because $f_v\ne0$ for $v\in A$: $x$ and $\theta f$ are the real
  and the imaginary part of $y$ on $A$. By \eqref{eq:Q-gauge},
  $Q(a,y)=Q\bigl(a',(x,y_1,y_0)\bigr)$, so in the new variables $Q$ does not
  depend on $\theta$. These directions contribute only zero eigenvalues, and
  we can ignore them. We write $a$ instead of $a'$ from now on.

  With respect to the same decomposition, we have
  \begin{equation}
    \label{eq:Q-blocks}
    H-\lambda=
    \begin{pmatrix}
      H_A-\lambda & H_{AZ_1} & 0\\
      H_{Z_1A} & H_{Z_1}-\lambda & H_{Z_1Z_0}\\
      0 & H_{Z_0Z_1} & H_{Z_0}-\lambda
    \end{pmatrix},
    \qquad
    Ba=
    \begin{pmatrix}
      \mathrm i\,b\\ B_1a\\ 0
    \end{pmatrix},
    \qquad b\in\R^A .
  \end{equation}
  The zeros in $H-\lambda$ are there because no edge joins $A$ to $Z_0$. For
  the same reason $Ba$ vanishes on $Z_0$. On $A$ it is purely imaginary,
  because in our gauge $f$ and the coefficients on the edges $e\subseteq A$
  are real. Let $E_1$ be the set of edges between $Z_1$ and $A$, and let
  $a_1\in\R^{E_1}$ be the corresponding part of $a$. On $Z_1$, the vector $Ba$
  depends only on $a_1$, so $B_1a=B_1a_1$ with the real linear map
  \begin{equation}
    \label{eq:B1-def}
    B_1\colon\R^{E_1}\to\C^{Z_1},\qquad
    (B_1a_1)_z=\mathrm i\sum_{o(e)=z,\ t(e)\in A}
    a_e\,h_e\,e^{\mathrm i\alpha_{0,e}}f_{t(e)} .
  \end{equation}
  Since $x$ is real,
  $\operatorname{Re}\langle x,\mathrm i\,b\rangle=0$. We substitute this into
  \eqref{eq:Q-def} and collect all terms that contain $y_1$:
  \begin{equation}
    \label{eq:Q-second}
    Q=\langle x,(H_A-\lambda)x\rangle
    +\langle y_0,(H_{Z_0}-\lambda)y_0\rangle
    -\sum_{e\subseteq A}\phi_e\,a_e^2
    +2\operatorname{Re}\langle y_1,\,B_1a_1+\ell\rangle ,
  \end{equation}
  where
  \begin{equation}
    \label{eq:Q-ell}
    \ell=\tfrac12(H_{Z_1}-\lambda)y_1+H_{Z_1A}x+H_{Z_1Z_0}y_0 .
  \end{equation}
  This is the place where we use \ref{item:G-linkage}: the map $B_1$ is onto, see
  \cref{fig:zeros}(b).
  Indeed, different components of $B_1a_1$ depend on disjoint sets of phases,
  and for every $z\in Z_1$ the terms of \eqref{eq:linkage} do not lie on one
  line, so their real linear combinations fill $\C$. Therefore, $B_1$ is an
  isomorphism between $(\ker B_1)^\perp$ and $\C^{Z_1}$. We write
  \begin{equation}
    \label{eq:B1-split}
    a_1=c+a_\perp,\qquad c\in\ker B_1,\quad a_\perp\in(\ker B_1)^\perp .
  \end{equation}
  Since $\ell$ does not depend on $a$, we can use
  $\eta=B_1a_\perp+\ell\in\C^{Z_1}$ as a variable in place of $a_\perp$.
  In the final variables,
  \begin{equation}
    \label{eq:Q-final}
    Q=\langle x,(H_A-\lambda)x\rangle
    +\langle y_0,(H_{Z_0}-\lambda)y_0\rangle
    -\sum_{e\subseteq A}\phi_e\,a_e^2
    +2\operatorname{Re}\langle y_1,\eta\rangle .
  \end{equation}
  The variables $x\in\R^A$, $y_0\in\C^{Z_0}$, $a_e$ with $e\subseteq A$, and
  $y_1,\eta\in\C^{Z_1}$ are independent. The form $Q$ does not depend on the
  remaining variables, which are $\theta$, $c$ and the phases on the edges
  inside $Z$.

  Let $k_A$ be the number of eigenvalues of $H_A$ below $\lambda$. The four
  terms of $Q$ have the following numbers of negative and positive
  eigenvalues:
  \begin{equation}
    \label{eq:Q-table}
    \renewcommand{\arraystretch}{1.6}
    \setlength{\arraycolsep}{12pt}
    \begin{array}{l|c|c}
      \text{term} & \text{negative} & \text{positive}\\
      \hline
      \langle x,(H_A-\lambda)x\rangle & k_A & |A|-1-k_A\\
      \langle y_0,(H_{Z_0}-\lambda)y_0\rangle & 2k_0 & 2(|Z_0|-k_0)\\
      -\sum_{e\subseteq A}\phi_e\,a_e^2 & \phi_+ & \phi_-\\
      2\operatorname{Re}\langle y_1,\eta\rangle & 2|Z_1| & 2|Z_1|
    \end{array}
  \end{equation}
  In the first line we used \ref{item:G-simple}; here $x$ is real and there
  is no doubling. In the second line we used that $\lambda$ is not an
  eigenvalue of $H_{Z_0}$. The last line follows from
  $2\operatorname{Re}\langle y_1,\eta\rangle
  =\frac12\lVert y_1+\eta\rVert^2-\frac12\lVert y_1-\eta\rVert^2$. Adding the columns
  and comparing with the first computation, we get
  \begin{align}
    \label{eq:sum-neg}
    2(k-1)+i_-&=k_A+2k_0+\phi_++2|Z_1|,\\
    \label{eq:sum-pos}
    2(N-k)+i_+&=(|A|-1-k_A)+2\bigl(|Z_0|-k_0\bigr)+\phi_-+2|Z_1| .
  \end{align}

  The principal submatrix of $H$ on $A\cup Z_0$ is block-diagonal and has
  $k_A+k_0$ eigenvalues below $\lambda$, while $H$ has $k-1$. Thus
  $j=(k-1)-(k_A+k_0)$, and $0\le j\le|Z_1|$ by the Cauchy interlacing
  theorem \cite[Theorem~4.3.28]{HornJohnson}.
  Subtracting $k-1=k_A+k_0+j$ from \eqref{eq:sum-neg} gives
  \eqref{eq:count-neg}, and subtracting
  $N-k=(|A|-1-k_A)+(|Z_0|-k_0)+(|Z_1|-j)$ from \eqref{eq:sum-pos} gives
  \eqref{eq:count-pos}.

  To prove the last claim, we rewrite \eqref{eq:sum-neg} and
  \eqref{eq:sum-pos} as
  \begin{equation}
    \label{eq:index-surplus}
    i_-=\bigl(\phi_+-k_A\bigr)+2\bigl(|Z_1|-j\bigr),\qquad
    i_+=\bigl(\phi_--(|A|-1-k_A)\bigr)+2j .
  \end{equation}
  The first term in each expression is nonnegative. Indeed, consider the
  subgraph induced by $A$, with the matrix $H_A$. It is connected by
  \ref{item:G-simple}, since otherwise $\lambda$ would be a multiple
  eigenvalue of $H_A$. By \ref{item:G-simple}, $\lambda$ is simple, the eigenvector $f_A$ has no zeros, and
  $\alpha_0$ is a critical point of this eigenvalue, since all $\phi_e$ are
  real. For this graph $Z_0=Z_1=\emptyset$ and $k-1=k_A$, so
  \eqref{eq:sum-neg} and \eqref{eq:sum-pos} say that $\phi_+-k_A$ and
  $\phi_--(|A|-1-k_A)$ are
  the numbers of negative and positive eigenvalues of the Hessian. So $i_+=0$ forces $j=0$, and $i_-=0$ forces
  $j=|Z_1|$.
\end{proof}

\begin{proof}[Proof of \cref{thm:oscillation}]
  If every zero has a neighbor in $A$, then $Z_0=\emptyset$, $Z_1=Z$, $k_0=0$, and
  \eqref{eq:count-neg} and \eqref{eq:count-pos} say that the two inequalities
  in \eqref{eq:edge-count} hold with slacks $|Z|-j$ and $j$. By the last
  sentence of \cref{prop:count}, $i_-=0$ gives $j=|Z|$, hence~\ref{item:D-min}, and
  $i_+=0$ gives $j=0$, hence~\ref{item:D-max}. If $Z=\emptyset$ both slacks vanish,
  which gives~\ref{item:D-no-zeros}.
\end{proof}

\section{Local to global: proofs of \texorpdfstring{\cref{thm:local-global,cor:IDS}}{Theorem C and Corollary C*}}
\label{sec:local-global}

In this section $G$ is again a finite connected graph, possibly with
loops and parallel edges. We prove \cref{prop:SOS}, then
\cref{thm:local-global}, and then \cref{cor:IDS}.
We use the notation of \cref{sec:intro-oscillation}: the signed weights
$\phi_e$ are defined in \eqref{eq:intro-weights}, and their counts
$\phi_\pm$ in \eqref{eq:intro-counts}.

\subsection{A sum of squares and the proof of \texorpdfstring{\cref{thm:local-global}}{Theorem C}}
\label{sec:transform}

The matrix $H_U$ does not involve the eigenvector $f$, so it may seem
surprising that the eigenvalue equation for $f$ says anything about
$H_U$. The point is that $H_U$ and $H_{\alpha_0}$ have the same potential $q$,
and the eigenvalue equation at $v\in A$ can be used to express $\lambda-q_v$
through the signed weights $\phi_e$.

The summand in \eqref{eq:sum-of-squares} does not depend
on the direction of $e=(v,w)$: passing from $e$ to $\bar e$ replaces the
vector inside the norm by its image under the unitary
$-e^{-\mathrm i\alpha_{0,e}}U_e^*$. For $s=1$ and
$U_e=e^{\mathrm i\alpha_{0,e}}$ this vector is
$e^{\mathrm i\alpha_{0,e}}(\psi_v/f_v-\psi_w/f_w)$, so every summand vanishes
at $\psi=f$.

\begin{proof}[Proof of \cref{prop:SOS}]
  Expand the summand for an edge $e\subseteq A$ with distinct ends $v$, $w$:
  \begin{align}
    \phi_e\Bigl\lVert e^{\mathrm i\alpha_{0,e}}\frac{\psi_v}{f_v}
      -U_e\frac{\psi_w}{f_w}\Bigr\rVert^2
    &=\frac{\phi_e}{\lvert f_v\rvert^2}\lVert \psi_v\rVert^2
    +\frac{\phi_e}{\lvert f_w\rvert^2}\lVert U_e\psi_w\rVert^2
    -2\operatorname{Re}\Bigl(
      \frac{\phi_e\,e^{-\mathrm i\alpha_{0,e}}}{\overline{f_v}f_w}\,
      \langle \psi_v,U_e\psi_w\rangle\Bigr)
    \nonumber\\
    \label{eq:SOS-expand}
    &=\frac{\phi_e}{\lvert f_v\rvert^2}\lVert \psi_v\rVert^2
    +\frac{\phi_e}{\lvert f_w\rvert^2}\lVert \psi_w\rVert^2
    -2h_e\operatorname{Re}\langle \psi_v,U_e\psi_w\rangle .
  \end{align}
  Here we used the unitarity of $U_e$ and
  $\phi_e=h_ee^{\mathrm i\alpha_{0,e}}\overline{f_v}f_w$. The last term is the
  contribution of $e$ to $\langle \psi,(\lambda-H_U)_A\psi\rangle$. For a loop
  at $v$, the same computation gives
  \begin{equation}
    \label{eq:SOS-loop}
    \phi_e\Bigl\lVert e^{\mathrm i\alpha_{0,e}}\frac{\psi_v}{f_v}
      -U_e\frac{\psi_v}{f_v}\Bigr\rVert^2
    =\frac{2\phi_e}{\lvert f_v\rvert^2}\lVert \psi_v\rVert^2
    -2h_e\operatorname{Re}\langle \psi_v,U_e\psi_v\rangle ,
  \end{equation}
  and the last term is again the contribution of $e$, now to the diagonal
  block at $v$.

  It remains to compare the terms with $\lVert \psi_v\rVert^2$, $v\in A$.
  Their total coefficient on the right of \eqref{eq:sum-of-squares} is
  $\lvert f_v\rvert^{-2}\sum_{o(e)=v}\phi_e$, where a loop contributes twice
  (recall that $\phi_e=0$ unless $e\subseteq A$).
  Here we used that $\phi_{\bar e}=\overline{\phi_e}=\phi_e$ is real. Multiplying the
  eigenvalue equation
  $q_vf_v+\sum_{o(e)=v}h_ee^{\mathrm i\alpha_{0,e}}f_{t(e)}=\lambda
  f_v$ by $\overline{f_v}/\lvert f_v\rvert^2$ gives
  \begin{equation}
    \label{eq:eigen-weights}
    \frac1{\lvert f_v\rvert^2}\sum_{o(e)=v}\phi_e=\lambda-q_v ,
  \end{equation}
  which is the coefficient on the left of \eqref{eq:sum-of-squares}.

  To prove the last claim, let $\mathcal H=\C^s$. Consider the vectors
  $\psi\in(\C^s)^V$ that vanish on $Z$ and for which all terms of \eqref{eq:sum-of-squares} with $\phi_e<0$ vanish. They form a
  subspace of codimension at most $s(\phi_-+|Z|)$, since each zero and each
  such edge gives $s$ linear conditions on $\psi$. On this subspace
  $\langle \psi,(\lambda-H_U)\psi\rangle$ is the sum of the remaining terms of
  \eqref{eq:sum-of-squares}, so it is nonnegative. By the min-max principle,
  $\lambda-H_U$ has at most $s(\phi_-+|Z|)$ negative eigenvalues, that is,
  $H_U$ has at most $s(\phi_-+|Z|)$ eigenvalues strictly above $\lambda$. The
  bound on the number of eigenvalues strictly below $\lambda$ is proved in the
  same way, using the terms with $\phi_e>0$.
\end{proof}

\begin{proof}[Proof of \cref{thm:local-global}]
  Since $\alpha_0$ is a critical point, $\phi_e$ is real for every
  $e\subseteq A$ by \eqref{eq:band-gradient}, so \cref{prop:SOS} applies. By
  its last claim and \cref{thm:oscillation}, $H_U$ has at most
  $s(\phi_-+|Z|)\le s(N-k+i_+)$ eigenvalues strictly above $\lambda$ and at
  most $s(\phi_++|Z|)\le s(k-1+i_-)$ strictly below. This is equivalent to
  \eqref{eq:local-global}.
\end{proof}

\subsection{Density of states and the proof of \texorpdfstring{\cref{cor:IDS}}{Corollary C*}}
\label{sec:proof-IDS}

\begin{figure}[t]
  \centering
  \includegraphics[width=0.85\textwidth]{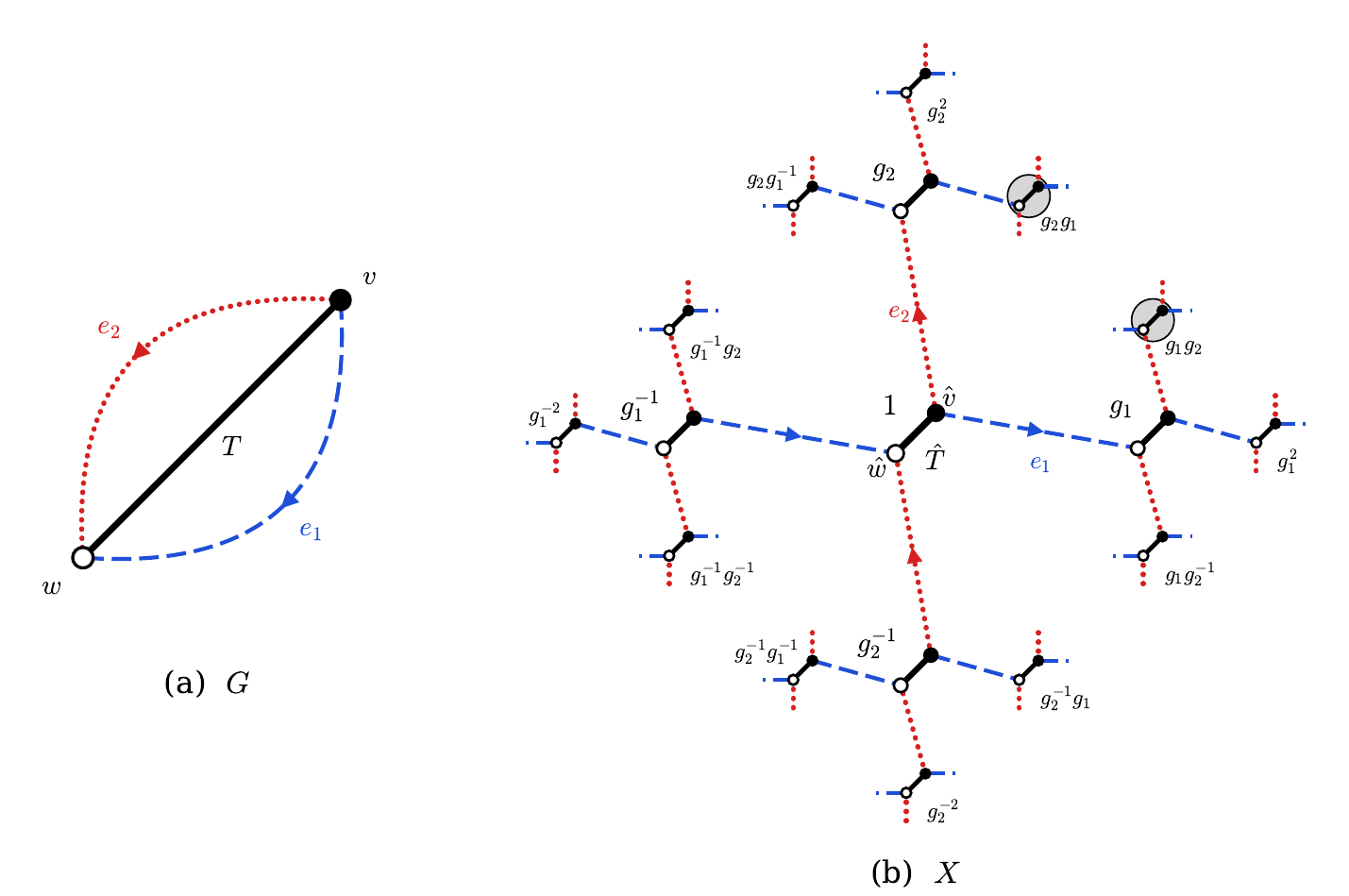}
  \caption{(a) The graph $G$ of \cref{fig:maxab}(a). (b) The universal cover
    $X$ of $G$. Its deck group $\Gamma$ is free, with the generators
    $g_1=g_{e_1}$ and $g_2=g_{e_2}$. The copies $g\hat T$ of the spanning tree
    are labeled by $g\in\Gamma$. The lifts of $e_1$ (dashed, blue) lead from
    the copy $g$ to the copy $gg_1$, and the lifts of $e_2$ (dotted, red) to
    the copy $gg_2$. The shaded copies have the same image in $G^\ab$.}
  \label{fig:univcover}
\end{figure}

Let $X\to G$ be a normal covering with deck group $\Gamma$.
Fix a spanning tree $T$ of $G$ and a lift $\hat T$ of $T$ to $X$, and
let $\hat v$ be the vertex of $\hat T$ over $v$. For a directed edge
$e=(v,w)$, the lift of $e$ starting at $\hat v$ ends at
$g_e\hat w$ for a unique $g_e\in\Gamma$; then $g_{\bar e}=g_e^{-1}$, and
$g_e=1$ for $e$ in $T$ (\cref{fig:univcover}). The map $\delta_{g\hat v}\mapsto\delta_g\otimes
\delta_v$ identifies $\ell^2(V(X))$ with $\ell^2(\Gamma)\otimes\C^V$, and
under this identification
\begin{equation}
  \label{eq:HX-lift}
  (H_X\psi)(g,v)=q_v\psi(g,v)
  +\sum_{o(e)=v}h_e\,\psi\bigl(gg_e,t(e)\bigr).
\end{equation}
Let $\rho(\gamma)\varphi(g)=\varphi(g\gamma)$ be the right regular
representation. By \eqref{eq:HX-lift}, $H_X$ is the unitary lift
\eqref{eq:H-U} with the unitaries $U_e=\rho(g_e)$ on the Hilbert
space $\ell^2(\Gamma)$ in place of $\C^s$.

The proof of \cref{cor:IDS} repeats the last paragraph of the proof of
\cref{prop:SOS}, with a trace in place of the number of eigenvalues divided
by $s$, since the nonzero spectral subspaces of $H_X$ have infinite dimension
when $\Gamma$ is infinite.

Let $\mathcal R$ be the von Neumann algebra generated by $\rho(\Gamma)$
\cite[Section~1.3]{AnaPop_factors}.
The functional
\begin{equation}
  \label{eq:group-trace}
  \tau(a)=\langle\delta_1,a\delta_1\rangle,\qquad a\in\mathcal R,
\end{equation}
is a trace on $\mathcal R$, that is, a positive linear functional with
$\tau(ab)=\tau(ba)$, and $\tau(1)=1$.
Equip $M_N(\mathcal R)$ with the trace
\begin{equation}
  \label{eq:matrix-trace}
  \tau_N(a)=\sum_{v\in V}\tau(a_{vv}).
\end{equation}
For projections $P,Q\in M_N(\mathcal R)$, let
$P\wedge Q$ be the projection onto the intersection of their ranges and
$P\vee Q$ the projection onto the closure of the sum of their ranges. Then
\begin{equation}
  \label{eq:kaplansky}
  \tau_N(P\vee Q)+\tau_N(P\wedge Q)=\tau_N(P)+\tau_N(Q),
\end{equation}
which is a consequence of Kaplansky's formula
\cite[Proposition~2.4.5]{AnaPop_factors}, and is the analog of the formula
$\dim(S+S')+\dim(S\cap S')=\dim S+\dim S'$ for finite-dimensional subspaces.
By \eqref{eq:HX-lift}, $H_X\in M_N(\mathcal R)$. Since $M_N(\mathcal R)$ is a
von Neumann algebra, it also contains the spectral projections of $H_X$, and
by \eqref{eq:IDS},
\begin{align}
  \label{eq:IDS-trace}
  N\,\mathcal N_X(x)=\tau_N\bigl(\mathbf 1_{(-\infty,x]}(H_X)\bigr).
\end{align}

\begin{proof}[Proof of \cref{cor:IDS}]
  Since $\alpha_0$ is a critical point, $\phi_e$ is real for every
  $e\subseteq A$ by \eqref{eq:band-gradient}.
  Let $P_+=\mathbf 1_{(\lambda,\infty)}(H_X)$ and
  $P_-=\mathbf 1_{(-\infty,\lambda)}(H_X)$. For $z\in Z$, let
  $S_z$ be the subspace of vectors $\psi$ with $\psi_z=0$. For an edge
  $e=(v,w)\subseteq A$ with $\phi_e<0$, let $S_e$ be the subspace on which the
  term of \eqref{eq:sum-of-squares} with this $e$ vanishes, where
  $\mathcal H=\ell^2(\Gamma)$, that is,
  \begin{equation}
    \label{eq:Se-def}
    S_e=\Bigl\{\psi\in\ell^2(\Gamma)^V:\
    e^{\mathrm i\alpha_{0,e}}\frac{\psi_v}{f_v}-U_e\frac{\psi_w}{f_w}=0\Bigr\},
    \qquad U_e=\rho(g_e).
  \end{equation}
  The projections onto these subspaces lie in
  $M_N(\mathcal R)$ and have trace $N-1$, or at least $N-1$ if $e$ is a loop.
  For $S_z$, the projection is diagonal, with entries $0$ at $z$ and $I$
  elsewhere.
  For $e=(v,w)$ with $v\ne w$, let $L\colon\ell^2(\Gamma)^V\to\ell^2(\Gamma)$
  be such that the equation in \eqref{eq:Se-def} is $L\psi=0$. Since
  $LL^*=(|f_v|^{-2}+|f_w|^{-2})I$ is a multiple of the identity, the projection onto $S_e^\perp$ is $L^*(LL^*)^{-1}L$. It is zero
  outside the components $v$ and $w$, where it is equal to
  \begin{equation}
    \label{eq:Se-projection}
    \frac1{|f_v|^2+|f_w|^2}
    \begin{pmatrix}
      |f_w|^2I & -\frac{\phi_e}{h_e}U_e\\[2pt]
      -\frac{\phi_e}{h_e}U_e^* & |f_v|^2I
    \end{pmatrix},
  \end{equation}
  so its entries lie in $\mathcal R$ and its trace is $1$. For a loop at $v$,
  the equation in \eqref{eq:Se-def} means that
  $U_e\psi_v=e^{\mathrm i\alpha_{0,e}}\psi_v$. Therefore the projection onto $S_e$ is
  diagonal, with the spectral projection
  $\mathbf 1_{\{e^{\mathrm i\alpha_{0,e}}\}}(U_e)\in\mathcal R$ at $v$ and $I$
  elsewhere, so its trace is at least $N-1$.

  Let $Q$ be the projection onto the intersection of these $\phi_-+|Z|$
  subspaces. By \eqref{eq:kaplansky}, each of them lowers the trace by at most
  $1$. For example, if $P_e$ is the projection onto $S_e$, then for every
  projection $P\in M_N(\mathcal R)$
  \begin{equation}
    \label{eq:trace-drop}
    \tau_N(P\wedge P_e)=\tau_N(P)+\tau_N(P_e)-\tau_N(P\vee P_e)
    \ge\tau_N(P)+(N-1)-N=\tau_N(P)-1 .
  \end{equation}
  Starting with $P=I$, whose trace is $N$, we get $\tau_N(Q)\ge N-\phi_--|Z|$.
  On $\operatorname{ran}Q$ the form
  $\langle \psi,(\lambda-H_X)\psi\rangle$ is nonnegative by \eqref{eq:sum-of-squares}, while it is
  strictly negative on nonzero vectors in $\operatorname{ran}P_+$. Therefore
  $P_+\wedge Q=0$, and \eqref{eq:kaplansky} gives
  \begin{equation}
    \label{eq:trace-above}
    \tau_N(P_+)\le N-\tau_N(Q)\le\phi_-+|Z|\le N-k+i_+ ,
  \end{equation}
  where the last inequality is \cref{thm:oscillation}. The same argument
  for $H_X-\lambda$, with the edges $\phi_e>0$, gives
  \begin{equation}
    \label{eq:trace-below}
    \tau_N(P_-)\le\phi_++|Z|\le k-1+i_- .
  \end{equation}
  For $\lambda'<\lambda$ we have
  $\mathbf 1_{(-\infty,\lambda']}(H_X)\le P_-$. Therefore, by
  \eqref{eq:IDS-trace},
  \begin{align}
    \label{eq:IDS-lower}
    N\mathcal N_X(\lambda)&=N-\tau_N(P_+)\ge k-i_+,\\
    \label{eq:IDS-upper}
    N\mathcal N_X(\lambda-0)&\le\tau_N(P_-)
    \le k-1+i_- ,
  \end{align}
  which is \eqref{eq:IDS-window}.
\end{proof}
\section{Containment: proofs of \texorpdfstring{\cref{thm:containment,cor:gap-labels}}{Theorem B and Corollary B*}}
\label{sec:proof-containment}

In this section we deduce \cref{thm:containment} from
\cref{thm:local-global}, and \cref{cor:gap-labels} from
\cref{thm:containment}. In \cref{sec:simple} we show that the eigenvalues at
the ends of a gap are simple if $G$ is a complete graph. In
\cref{sec:containment-matrices} we prove \cref{thm:containment} for unitary
lifts by matrices, first for complete graphs with generic data, and then for
all graphs and data by approximation. In \cref{sec:containment-hilbert} we
extend the result to arbitrary Hilbert spaces by reduction to
finite-dimensional subspaces. In \cref{sec:proof-gap-labels} we prove
\cref{cor:gap-labels} by deforming the edge unitaries to the identity.

\subsection{Simplicity when all vertices are adjacent}
\label{sec:simple}

\begin{lemma}
  \label{lem:simple-semi-gapped}
  Let $G$ be a finite graph, possibly with loops and parallel edges, in
  which every two distinct vertices are adjacent, with arbitrary data
  $q\in\R^V$, $h\in(0,\infty)^E$. If
  $\lambda_k$ has a local maximum at $\alpha_0$ with
  $\lambda_{k+1}(\alpha_0)>\lambda_k(\alpha_0)$, or a local minimum with
  $\lambda_{k-1}(\alpha_0)<\lambda_k(\alpha_0)$, then $\lambda_k(\alpha_0)$ is a simple
  eigenvalue of $H_{\alpha_0}$.
\end{lemma}

\Cref{lem:simple-semi-gapped} is similar to the Jahn--Teller theorem
\cite{JahTel_prsa37}, by which a molecule, unless it is linear, cannot be
stable in an electronic state with orbital degeneracy. In both cases, a
multiple eigenvalue splits to first order in some direction in the space of
parameters, so its highest branch cannot have a local maximum there, and its
lowest branch cannot have a local minimum.

\begin{figure}[t]
  \centering
  \includegraphics[width=0.85\textwidth]{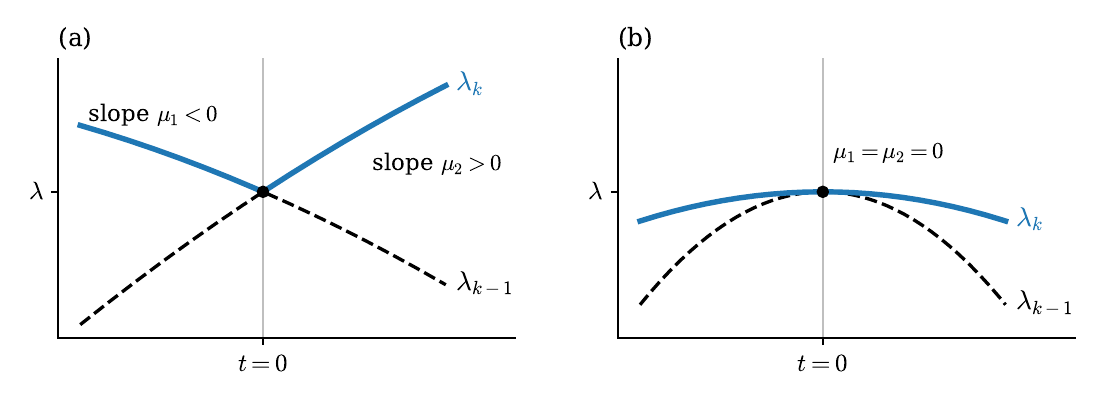}
  \caption{The branches of a double eigenvalue $\lambda$ along a line
    $\alpha_0+ta$: $\lambda_k$ (solid, blue) and $\lambda_{k-1}$ (dashed,
    black). (a) If the eigenvalue splits to first order, $\lambda_k$ has no
    local maximum at $t=0$. (b) At a local maximum of $\lambda_k$, all slopes
    $\mu_i$ are zero.}
  \label{fig:splitting}
\end{figure}

\begin{proof}
  Consider a local maximum; the case of a minimum is symmetric. Let
  $\lambda=\lambda_k(\alpha_0)$ have multiplicity $m$. Since
  $\lambda_{k+1}(\alpha_0)>\lambda$, the eigenvalue $\lambda$ occupies
  the indices $k-m+1,\dots,k$. Let $F$ be an $N\times m$ matrix whose
  columns form an orthonormal basis of the eigenspace, and denote its
  rows by $F_v\in\C^{1\times m}$.

  Fix a direction $a\in\R^E$ and let
  $H'_a=\frac{d}{dt}H_{\alpha_0+ta}|_{t=0}$. By analytic
  perturbation theory, the $m$ eigenvalue branches of $H_{\alpha_0+ta}$
  near $\lambda$ are $\lambda+t\mu_i+o(t)$, where $\mu_1\le\dots\le\mu_m$
  are the eigenvalues of the Hermitian matrix $F^*H'_a F$. Since
  $\lambda_k$ is the highest of these branches, its slope at $t=0$ is $\mu_m$
  from the right and $\mu_1$ from the left (\cref{fig:splitting}).
  A local maximum forces $\mu_m\le0$ and $\mu_1\ge0$, so
  $F^*H'_a F=0$ for every $a$.

  Take $a$ to be the indicator of one edge $e=(v,w)$, $v\ne w$, and put
  $\Phi_e=h_ee^{\mathrm i\alpha_{0,e}}\,F_v^*F_w$, an $m\times m$ matrix.
  Then
  $F^*H'_a F=\mathrm i(\Phi_e-\Phi_e^*)=-2\operatorname{Im}\Phi_e$, so
  $\Phi_e$ is Hermitian. This is
  the analog of $\phi_e$ being real at a critical point: if $m=1$, then
  $\Phi_e=\phi_e$.
  If $F_v\ne0$ and $F_w\ne0$, the range of $\Phi_e$ is spanned by $F_v^*$
  and the range of $\Phi_e^*$ by $F_w^*$; hence $F_v$ and $F_w$ are
  collinear. Since every two distinct vertices are adjacent, all nonzero rows
  of $F$ are collinear, so $\operatorname{rank}F\le1$. The columns of
  $F$ are orthonormal, so $m=1$.
\end{proof}

\begin{remark}
  \label{rem:simple-general}
  The adjacency of all vertices is used only in the last step of the proof. On any
  connected graph with arbitrary data, the same argument shows that
  $F_v$ and $F_w$ are collinear whenever $v$ and $w$ are adjacent and both rows
  are nonzero. Hence \cref{lem:simple-semi-gapped} holds on any
  connected $G$ whenever the set $\{v:\ F_v\ne0\}$ induces a connected
  subgraph. This happens, for instance, when some eigenvector
  of $\lambda$ has no zero entry.
  Without such an assumption, two eigenfunctions may be engineered to
  have non-neighboring support and the same eigenvalue.
\end{remark}

\subsection{Unitary lifts by matrices}
\label{sec:containment-matrices}

We first establish the difficult direction of \cref{thm:containment}, the
inclusion ``$\subseteq$'' in \eqref{eq:containment-equality}, for
finite-dimensional lifts, that is, for $\mathcal H=\C^s$.

\begin{proposition}
  \label{prop:containment-matrices}
  Let $G$ be a finite connected graph, possibly with loops and parallel
  edges, with arbitrary data $q\in\R^V$, $h\in(0,\infty)^E$. Then $\spec H_U\subseteq\spec H^\ab$ for every
  $s\ge1$ and $U\in\Ugp(s)^E$.
\end{proposition}

\begin{proof}
  We show that a gap of $\spec H^\ab$ contains no eigenvalues of $H_U$. We
  would like to apply \cref{thm:local-global} at the ends of the gap.
  Its hypotheses hold there if the data are generic and every two distinct
  vertices are adjacent, but they may fail in general. We therefore prove the
  claim in this special case first, and then reduce the general case to it by
  adding the missing edges to $G$, with small coefficients that tend to zero.

  \emph{Step 1: generic data, all vertices adjacent.} Suppose that the
  data are generic and that every two distinct vertices of $G$ are
  adjacent. Each band is a continuous
  function on the torus $\T^E$, so its range is the interval
  $[\min\lambda_j,\max\lambda_j]$, and by \eqref{eq:Floquet} $\spec H^\ab$
  is the union of these intervals. Since $\lambda_j\le\lambda_{j+1}$
  pointwise, both $\min\lambda_j$ and $\max\lambda_j$ are nondecreasing
  in $j$.

  Let $x\notin\spec H^\ab$ and let $(a,b)$ be the gap of
  $\spec H^\ab$ containing $x$. Suppose first that $a$ and $b$ are
  finite. Then there is $k\in\{1,\dots,N-1\}$ with
  \begin{equation}
    \label{eq:gap-endpoints}
    a=\max_{\T^E}\lambda_k,\qquad b=\min_{\T^E}\lambda_{k+1}.
  \end{equation}
  The claim of the proposition follows from the estimate
  \begin{equation}
    \label{eq:gap-excluded}
    \lambda_{sk}(H_U)\le a<x<b\le\lambda_{sk+1}(H_U).
  \end{equation}
  For the first inequality, let $\alpha_a$ be a point with
  $\lambda_k(\alpha_a)=a$. It is a global, hence local, maximum of
  $\lambda_k$, and $\lambda_{k+1}(\alpha_a)\ge b>a$. By
  \cref{lem:simple-semi-gapped}, $a$ is a simple eigenvalue of
  $H_{\alpha_a}$, so $\alpha_a$ is a critical point of $\lambda_k$. Every
  vertex where the eigenvector vanishes is adjacent to every vertex where it
  does not. Thus the hypotheses of \cref{thm:local-global} hold at
  $\alpha_a$, and \eqref{eq:local-global-max} gives $\lambda_{sk}(H_U)\le a$.
  The last inequality in \eqref{eq:gap-excluded} is proved in the same way,
  using a minimum of $\lambda_{k+1}$, where $i_-=0$, and the right inequality
  in \eqref{eq:local-global} with $k$ replaced by $k+1$. Semi-infinite
  gaps are treated similarly, using their only finite end.

  \emph{Step 2: arbitrary graph and data.} Let $\hat G$ be the graph
  obtained from $G=(V,E)$ by adding one edge between every two distinct
  vertices that are not adjacent. Extend $h$ by $0$ to the added edges,
  and put $U_e=I_s$ on them; this does not change $H_U$. By
  \cref{lem:generic-dense}, there are generic data $(q^n,h^n)\to(q,h)$ on
  $\hat G$. Let
  $H^n_U$ be the unitary lift with these data, and let $H^{n,\ab}$ be the
  corresponding operator on the maximal abelian cover of $\hat G$. Let
  $x\notin\spec H^\ab$. By Step~1, for every $\psi\in(\C^s)^V$
  \begin{equation}
    \label{eq:approximation-bound}
    \lVert(H_U-x)\psi\rVert=\lim_{n\to\infty}\lVert(H^n_U-x)\psi\rVert
    \ge\lim_{n\to\infty}\operatorname{dist}(x,\spec H^{n,\ab})\,\lVert \psi\rVert
    =\operatorname{dist}(x,\spec H^\ab)\,\lVert \psi\rVert ,
  \end{equation}
  so $x\notin\spec H_U$. The last equality follows from
  \eqref{eq:Floquet}, because $H^n_\alpha\to H_{\alpha|_E}$ uniformly in the phases $\alpha$ on the edges
  of $\hat G$.
\end{proof}

\subsection{Arbitrary Hilbert spaces}
\label{sec:containment-hilbert}

The vector $H_U\psi$ involves every edge unitary only through its values on two
vectors. This allows us to replace the edge unitaries by matrices, for one
vector $\psi$ at a time.

\begin{proof}[Proof of \cref{thm:containment}]
  If
  $U_e=e^{\mathrm i\alpha_e}I$, then $H_U=H_\alpha\otimes I$ has the same
  spectrum as $H_\alpha$. By \eqref{eq:Floquet}, the union in
  \eqref{eq:containment-equality} contains $\spec H^\ab$.

  For the opposite inclusion, let $U$ be arbitrary and let
  $x\in\R\setminus\spec H^\ab$. As in Step~2 of the proof of
  \cref{prop:containment-matrices}, we bound $\lVert(H_U-x)\psi\rVert$ from below
  for every nonzero $\psi\in\mathcal H^V$. For every edge choose one of its two
  directions, $e=(v,w)$. Let $K\subseteq\mathcal H$ be the span of the vectors
  $\psi_v$, $v\in V$, and of $U_e\psi_w$ and $U_e^*\psi_v$ for all edges $e=(v,w)$; it
  is finite-dimensional. We now construct edge unitaries $W_e\in\Ugp(K)$ such
  that $H_W\psi=H_U\psi$.

  The operator $U_e$ maps $\operatorname{span}\{\psi_w,U_e^*\psi_v\}$ isometrically onto
  $\operatorname{span}\{U_e\psi_w,\psi_v\}$. Both subspaces lie in $K$ and have the
  same dimension, so this isometry extends to a unitary operator $W_e$ on
  $K$. Put $W_{\bar e}=W_e^*$. Then $W_e\psi_w=U_e\psi_w$ and
  $W_{\bar e}\psi_v=U_{\bar e}\psi_v$. These are the only values of the edge
  unitaries that enter $H_U\psi$, so $H_W\psi=H_U\psi$.

  By \cref{prop:containment-matrices}, $\spec H_W\subseteq\spec H^\ab$, so
  \begin{equation}
    \label{eq:restriction-bound}
    \lVert(H_U-x)\psi\rVert=\lVert(H_W-x)\psi\rVert
    \ge\operatorname{dist}(x,\spec H^\ab)\,\lVert \psi\rVert .
  \end{equation}
  The matrices $W_e$ depend on $\psi$, but the bound does not. Since $H_U$ is
  self-adjoint, $x\notin\spec H_U$.
\end{proof}

\subsection{Gap labels}
\label{sec:proof-gap-labels}

\begin{proof}[Proof of \cref{cor:gap-labels}]
  We deform the edge unitaries to the identity; by \cref{thm:containment}, the
  gap stays open along the way, so the trace of the spectral projection below
  the gap is the same for $H_U$ and for $H_0\otimes I$.

  For a normal covering $X\to G$, let $\mathcal M=\mathcal R$ with the trace
  $\tau$ of \cref{sec:proof-IDS}, and let $U_e=\rho(g_e)$, so that $H_U=H_X$.
  For $U\in\Ugp(s)^E$, let $\mathcal M=M_s(\C)$ and
  $\tau=\frac1s\operatorname{tr}$. In both cases $\mathcal M$ is a von Neumann
  algebra that contains all $U_e$.

  Define $\tau_N$ on $M_N(\mathcal M)$ by
  \eqref{eq:matrix-trace}, and let $x$ be a point of the gap. By \eqref{eq:IDS-trace} in the
  first case and \eqref{eq:counting} in the second, the claim is that
  \begin{equation}
    \label{eq:trace-label}
    \tau_N\bigl(\mathbf 1_{(-\infty,x]}(H_U)\bigr)=k .
  \end{equation}

  For every edge choose one of its two directions $e$. A von Neumann algebra
  contains the bounded Borel functions of its unitary elements, so
  $U_e=e^{\mathrm iA_e}$ with $A_e=A_e^*\in\mathcal M$. For $t\in[0,1]$ let
  $U_e(t)=e^{\mathrm itA_e}$ and $U_{\bar e}(t)=U_e(t)^*$, and let
  $H_{U(t)}\in M_N(\mathcal M)$ be the unitary lift with these edge unitaries.
  At $t=0$ all edge unitaries are $I$, so $H_{U(0)}=H_0\otimes I$. Put
  \begin{equation}
    \label{eq:projection-path}
    P(t)=\mathbf 1_{(-\infty,x]}\bigl(H_{U(t)}\bigr)\in M_N(\mathcal M),
    \qquad P(0)=\mathbf 1_{(-\infty,x]}(H_0)\otimes I .
  \end{equation}
  Hence $\tau_N(P(0))$ is the rank of $\mathbf 1_{(-\infty,x]}(H_0)$, which is
  $k$, while $\tau_N(P(1))$ is the left side of \eqref{eq:trace-label}. It
  remains to show that $\tau_N(P(t))$ does not depend on $t$.

  The operators $H_{U(t)}$ depend continuously on $t$ in norm. By
  \cref{thm:containment}, $\spec H_{U(t)}\subseteq\spec H^\ab$, so the
  distance from $x$ to $\spec H_{U(t)}$ is bounded below uniformly in $t$.
  Therefore $P(t)$ depends continuously on $t$ in norm. If
  $P,P'\in M_N(\mathcal M)$ are projections with $\lVert P-P'\rVert<1$, then
  the operator
  \begin{equation}
    \label{eq:projection-intertwiner}
    L=PP'+(I-P)(I-P')=I+(P-P')(2P'-I)
  \end{equation}
  is invertible, and $PL=PP'=LP'$ (cf.\
  \cite[Lemma~8.3.3]{DollSchulzBaldesWaterstraat_SpectralFlow}). Hence
  \begin{equation}
    \label{eq:equal-traces}
    \tau_N(P)=\tau_N(LP'L^{-1})=\tau_N(P'),
  \end{equation}
  so $\tau_N(P(t))$ is locally constant in $t$, and therefore constant.
\end{proof}

\section{No gaps: proof of \texorpdfstring{\cref{thm:no-gaps}}{Theorem A}}
\label{sec:proof-no-gaps}

In this section we deduce \cref{thm:no-gaps} from \cref{thm:containment}.
For every $x\in[-1,1]$ we construct edge unitaries $U_e\in\Ugp(2)$ such that
the random walk on $G$ lifted with these unitaries has the eigenvalue $x$; by
\cref{thm:containment}, $x$ then belongs to $\spec P_w^\ab$. Thus we need
\cref{thm:containment} only for $s=2$.

Let $G$ be as in \cref{thm:no-gaps}. Recall that
\begin{equation}
  \label{eq:walk-recall}
  D_w(v)=\sum_{o(e)=v}w_e
  \qquad\text{and}\qquad
  p(v,e)=\frac{w_e}{D_w(v)}\quad\text{for } o(e)=v.
\end{equation}

Condition \eqref{eq:half-condition} says that at every vertex $v$ no
weight $w_e$, $o(e)=v$, exceeds half of their sum. This is the classical
condition for these weights to be the side lengths of a closed,
possibly degenerate, polygon in the plane; see, e.g.,
\cite[Lemma~1]{KapMil_jdg95}. Hence there are real numbers $\xi_e$, one for each
directed edge $e\in\vec E$, with
\begin{equation}
  \label{eq:roots-sum}
  \sum_{o(e)=v}w_e\,e^{\mathrm i\xi_e}=0\qquad\text{for every vertex } v.
\end{equation}
The numbers $\xi_e$
are chosen independently at each vertex: no compatibility between
$\xi_e$ and $\xi_{\bar e}$ is required.

For $k\in[0,\pi]$ and every $e\in\vec E$ let
\begin{equation}
  \label{eq:certificate-gain}
  U_e=\begin{pmatrix}
        \cos k & \sin k\,e^{-\mathrm i\xi_{\bar e}}\\
        \sin k\,e^{\mathrm i\xi_e} & -\cos k\,e^{\mathrm i(\xi_e-\xi_{\bar e})}
      \end{pmatrix}.
\end{equation}
Its columns are orthonormal, so $U_e\in \Ugp(2)$, and exchanging $e$ and
$\bar e$ gives $U_{\bar e}=U_e^*$.\footnote{For graphs in which every vertex has even degree, choosing $\xi_e$ from $\{0,\pi\}$,
with $\xi_{\bar e}\ne\xi_e$, is the construction of Higuchi and Shirai
\cite[Proposition~3.6]{HS99} for $w_e\equiv1$.} These edge unitaries define the operator
$A_{w,U}$ on $(\C^2)^V$ by
\begin{equation}
  \label{eq:AwU}
  (A_{w,U}f)(v)=\sum_{o(e)=v}w_e\,U_e\,f\bigl(t(e)\bigr).
\end{equation}

\begin{proof}[Proof of \cref{thm:no-gaps}]
  \emph{Step 1: $\spec P_w^\ab\subseteq[-1,1]$.} This is well
  known (see, e.g., \cite[Sec.~2.C]{woess_rwgraphs}); we include the short
  direct argument. The operator $P_w^\ab$ is self-adjoint on
  $\ell^2(D_w^\ab)$, where $D_w^\ab$ denotes the weighted degree lifted to $G^\ab$.
  For $f$ in this space,
  \begin{align}
    \lvert\langle f,P_w^\ab f\rangle_{D_w^\ab}\rvert
    &\le\sum_{e\in\vec E(G^\ab)}w_e\lvert f(o(e))\rvert\,\lvert f(t(e))\rvert
    \nonumber\\
    \label{eq:Pw-norm}
    &\le\frac12\sum_{e\in\vec E(G^\ab)}w_e\bigl(\lvert f(o(e))\rvert^2+\lvert f(t(e))\rvert^2\bigr)
    =\lVert f\rVert_{D_w^\ab}^2 ,
  \end{align}
  so $\lVert P_w^\ab\rVert\le1$.

  \emph{Step 2: a vector in the kernel.} Fix $x\in[-1,1]$, write $x=\cos k$
  with $k\in[0,\pi]$, and let $U$ be the edge unitaries
  \eqref{eq:certificate-gain}. Let $\psi\in(\C^2)^V$ be the vector
  with $\psi(v)=(1,0)^T$ at every vertex $v$. By
  \eqref{eq:AwU} and \eqref{eq:roots-sum},
  \begin{align}
    (A_{w,U}\psi)(v)
    =\sum_{o(e)=v}w_e\,U_e\begin{pmatrix}1\\0\end{pmatrix}
    &=\begin{pmatrix}\cos k\sum_{o(e)=v}w_e\\[2pt]
                    \sin k\sum_{o(e)=v}w_ee^{\mathrm i\xi_e}\end{pmatrix}
    \nonumber\\
    \label{eq:certificate-sum}
    &=\begin{pmatrix}x\,D_w(v)\\0\end{pmatrix}
    =x\,D_w(v)\,\psi(v).
  \end{align}
  Thus $A_{w,U}-xD_w$ has the nonzero vector $\psi$ in its kernel.

  \emph{Step 3: back to $G^\ab$.} Consider the data $q_v=-xD_w(v)$ and
  $h_e=w_e$ on $G$. Then $A_{w,U}-xD_w$ is the matrix $H_U$ of \eqref{eq:H-U}
  for these data, so $0\in\spec H_U$ by Step 2. The corresponding operator on
  $G^\ab$ is
  \begin{equation}
    \label{eq:Hab-walk}
    H^\ab=A_w^\ab-xD_w^\ab=D_w^\ab\bigl(P_w^\ab-x\bigr).
  \end{equation}
  By \cref{thm:containment}, $0\in\spec H^\ab$. Since $D_w^\ab$ is bounded with bounded inverse,
  and $\ell^2(D_w^\ab)$ and $\ell^2$ have equivalent norms,
  \eqref{eq:Hab-walk} shows that $P_w^\ab-x$ is not invertible, that is,
  $x\in\spec P_w^\ab$.

  By Steps 2 and 3, every $x\in[-1,1]$ lies in $\spec P_w^\ab$, and by
  Step 1 there is nothing else.
\end{proof}

\section*{Acknowledgments}

The authors thank Charles Bordenave and Jorge Garza-Vargas for their advice and
encouragement. 
The authors thank Peter Kuchment for introducing them to the conjecture of Higuchi and Shirai.
G.B. was supported in part by the National Science Foundation
grant DMS-2510345. Work by D. S. B. was supported by the Low-Energy AI-Informed Phase Transitions (UC-LEAP) project as part of the University of California AI Science at Scale initiative. Part of this work was conducted while M.F.~was a research fellow and G.B.~ was a visiting scientist at the Simons Institute for the Theory of Computing; both are grateful for the hospitable and productive atmosphere the institute provided. ChatGPT (OpenAI) was used to formulate an initial proof of the
conjecture of Higuchi and Shirai. It was later extended to \cref{thm:no-gaps}
and the other results of this paper with the assistance of Claude (Anthropic).
All arguments were checked by the authors, who take full
responsibility for the content.
\bibliographystyle{siam}
\bibliography{sunada_verified}

@article{HS99,
  author = {Higuchi, Yusuke and Shirai, Tomoyuki},
  title = {A remark on the spectrum of magnetic {Laplacian} on a graph},
  journal = {Yokohama Math. J.},
  volume = {47},
  number = {Special Issue},
  year = {1999},
  pages = {129--141},
  url = {https://ynu.repo.nii.ac.jp/record/6952/files/YMJ_47_Special_1999_129-141.pdf}
}

@incollection{HS04,
  author = {Higuchi, Yusuke and Shirai, Tomoyuki},
  title = {Some spectral and geometric properties for infinite graphs},
  booktitle = {Discrete Geometric Analysis},
  series = {Contemporary Mathematics},
  volume = {347},
  publisher = {American Mathematical Society},
  address = {Providence, RI},
  year = {2004},
  pages = {29--56},
  doi = {10.1090/conm/347/06265}
}

@article{FLP,
  author = {Fabila-Carrasco, John Stewart and Lled{\'o}, Fernando and Post, Olaf},
  title = {Spectral gaps and discrete magnetic {Laplacians}},
  journal = {Linear Algebra Appl.},
  volume = {547},
  year = {2018},
  pages = {183--216},
  doi = {10.1016/j.laa.2018.02.006},
  eprint = {1710.01157},
  archivePrefix = {arXiv},
  url = {https://arxiv.org/abs/1710.01157}
}

@article{Berkolaiko2013,
  author={Berkolaiko, Gregory},
  title={Nodal count of graph eigenfunctions via magnetic perturbation},
  journal={Anal. PDE},
  volume={6}, number={5}, pages={1213--1233}, year={2013},
  doi={10.2140/apde.2013.6.1213},
  url={https://arxiv.org/abs/1110.5373}
}

@article{CdV2013,
  author={Colin de Verdi{\`e}re, Yves},
  title={Magnetic interpretation of the nodal defect on graphs},
  journal={Anal. PDE},
  volume={6}, number={5}, pages={1235--1242}, year={2013},
  doi={10.2140/apde.2013.6.1235},
  url={https://msp.org/apde/2013/6-5/apde-v6-n5-p09-p.pdf}
}

@misc{ABG2025,
  author={Alon, Lior and Berkolaiko, Gregory and Goresky, Mark},
  title={Smooth critical points of eigenvalues on the torus of magnetic perturbations of graphs},
  year={2025},
  eprint={2505.17215}, archivePrefix={arXiv}, primaryClass={math-ph},
  note = {arXiv:2505.17215v1, 22 May 2025. \url{https://arxiv.org/abs/2505.17215v1}},
  url={https://arxiv.org/abs/2505.17215v1}
}

@article{BorCol_am19,
  author={Bordenave, Charles and Collins, Beno{\^\i}t},
  title={Eigenvalues of random lifts and polynomials of random permutation matrices},
  journal={Ann. of Math. (2)},
  volume={190},
  number={3},
  pages={811--875},
  year={2019},
  doi={10.4007/annals.2019.190.3.3}
}

@article{BorCol_im24,
  author={Bordenave, Charles and Collins, Beno{\^\i}t},
  title={Strong asymptotic freeness for independent uniform variables on compact groups associated to nontrivial representations},
  journal={Invent. Math.},
  volume={237},
  number={1},
  pages={221--273},
  year={2024},
  doi={10.1007/s00222-024-01259-z}
}

@misc{BorCol_prep23,
  author={Bordenave, Charles and Collins, Beno{\^\i}t},
  title={Norm of matrix-valued polynomials in random unitaries and permutations},
  year={2023},
  eprint={2304.05714}, archivePrefix={arXiv}, primaryClass={math.PR},
  note={arXiv:2304.05714}
}

@article{Zas_jctb89,
  author={Zaslavsky, Thomas},
  title={Biased graphs. {I}. {B}ias, balance, and gains},
  journal={J. Combin. Theory Ser. B},
  volume={47},
  number={1},
  pages={32--52},
  year={1989},
  doi={10.1016/0095-8956(89)90063-4}
}

@article{SinWu_cpam12,
  author={Singer, Amit and Wu, Hau-Tieng},
  title={Vector diffusion maps and the connection {L}aplacian},
  journal={Comm. Pure Appl. Math.},
  volume={65},
  number={8},
  pages={1067--1144},
  year={2012},
  doi={10.1002/cpa.21395}
}

@article{Ken_ap11,
  author={Kenyon, Richard},
  title={Spanning forests and the vector bundle {L}aplacian},
  journal={Ann. Probab.},
  volume={39},
  number={5},
  pages={1983--2017},
  year={2011},
  doi={10.1214/10-AOP596}
}

@misc{BerBroGor_prep25,
      title={Oscillation of graph eigenfunctions},
      author={Berkolaiko, G. and Bronski, J. C. and Goresky, M.},
      year={2025},
      note={preprint {\tt arXiv:2507.22200}},
      primaryClass={math.SP},
      url={https://arxiv.org/abs/2507.22200},
}

@article {BerCanCoxMar_paa22,
    AUTHOR = {Berkolaiko, Gregory and Canzani, Yaiza and Cox, Graham and
              Marzuola, Jeremy Louis},
     TITLE = {A local test for global extrema in the dispersion relation of
              a periodic graph},
   JOURNAL = {Pure Appl. Anal.},
    VOLUME = {4},
      YEAR = {2022},
    NUMBER = {2},
     PAGES = {257--286},
       DOI = {10.2140/paa.2022.4.257},
}

@BOOK{BerKuc_graphs,
  title = {Introduction to Quantum Graphs},
  publisher = {AMS},
  year = {2013},
  author = {Berkolaiko, G. and Kuchment, P.},
  volume = {186},
  series = {Mathematical Surveys and Monographs}
}

@book {Sunada_TopologicalCrystallography,
    AUTHOR = {Sunada, Toshikazu},
     TITLE = {Topological crystallography},
    SERIES = {Surveys and Tutorials in the Applied Mathematical Sciences},
    VOLUME = {6},
      NOTE = {With a view towards discrete geometric analysis},
 PUBLISHER = {Springer, Tokyo},
      YEAR = {2013},
     PAGES = {xii+229},
       DOI = {10.1007/978-4-431-54177-6},
}

@article {KapMil_jdg95,
    AUTHOR = {Kapovich, Michael and Millson, John},
     TITLE = {On the moduli space of polygons in the {E}uclidean plane},
   JOURNAL = {J. Differential Geom.},
    VOLUME = {42},
      YEAR = {1995},
    NUMBER = {2},
     PAGES = {430--464},
       URL = {http://projecteuclid.org/euclid.jdg/1214457237},
}

@book {LevinPeres_markovmixing,
    AUTHOR = {Levin, David A. and Peres, Yuval},
     TITLE = {Markov chains and mixing times},
   EDITION = {Second},
      NOTE = {With contributions by Elizabeth L. Wilmer},
 PUBLISHER = {American Mathematical Society, Providence, RI},
      YEAR = {2017},
     PAGES = {xvi+447},
       DOI = {10.1090/mbk/107},
}

@book {woess_rwgraphs,
    AUTHOR = {Woess, Wolfgang},
     TITLE = {Random walks on infinite graphs and groups},
    SERIES = {Cambridge Tracts in Mathematics},
    VOLUME = {138},
 PUBLISHER = {Cambridge University Press},
   ADDRESS = {Cambridge},
      YEAR = {2000},
     PAGES = {xii+334},
}

@book {Asboth_book,
    AUTHOR = {Asb\'{o}th, J\'{a}nos K. and Oroszl\'{a}ny, L\'{a}szl\'{o} and
              P\'{a}lyi, Andr\'{a}s},
     TITLE = {A short course on topological insulators},
    SERIES = {Lecture Notes in Physics},
    VOLUME = {919},
      NOTE = {Band structure and edge states in one and two dimensions},
 PUBLISHER = {Springer, Cham},
      YEAR = {2016},
     PAGES = {xiii+166},
      ISBN = {978-3-319-25605-4; 978-3-319-25607-8},
       DOI = {10.1007/978-3-319-25607-8},
}

@article {SuSchHee_prl79,
    AUTHOR = {Su, W. P. and Schrieffer, J. R. and Heeger, A. J.},
     TITLE = {Solitons in polyacetylene},
   JOURNAL = {Phys. Rev. Lett.},
    VOLUME = {42},
      YEAR = {1979},
     PAGES = {1698--1701},
       DOI = {10.1103/PhysRevLett.42.1698},
}

@article {Bot_am54,
    AUTHOR = {Bott, Raoul},
     TITLE = {Nondegenerate critical manifolds},
   JOURNAL = {Ann. of Math. (2)},
    VOLUME = {60},
      YEAR = {1954},
     PAGES = {248--261},
       DOI = {10.2307/1969631},
}

@article {BanHur_em04,
    AUTHOR = {Banyaga, Augustin and Hurtubise, David E.},
     TITLE = {A proof of the {M}orse--{B}ott lemma},
   JOURNAL = {Expo. Math.},
    VOLUME = {22},
      YEAR = {2004},
    NUMBER = {4},
     PAGES = {365--373},
       DOI = {10.1016/S0723-0869(04)80014-8},
}

@article{Wil_prd74,
    AUTHOR = {Wilson, Kenneth G.},
     TITLE = {Confinement of quarks},
   JOURNAL = {Phys. Rev. D},
    VOLUME = {10},
      YEAR = {1974},
    NUMBER = {8},
     PAGES = {2445--2459},
       DOI = {10.1103/PhysRevD.10.2445},
}

@article{BanSinSpi_simax13,
    AUTHOR = {Bandeira, Afonso S. and Singer, Amit and Spielman, Daniel A.},
     TITLE = {A {C}heeger inequality for the graph connection {L}aplacian},
   JOURNAL = {SIAM J. Matrix Anal. Appl.},
    VOLUME = {34},
      YEAR = {2013},
    NUMBER = {4},
     PAGES = {1611--1630},
       DOI = {10.1137/120875338},
}

@misc{BorGar_pc26,
    AUTHOR = {Bordenave, Charles and Garza-Vargas, Jorge},
     TITLE = {Private communication},
      YEAR = {October 2026},
}

@article{AviBreSim_am20,
    AUTHOR = {Avni, Nir and Breuer, Jonathan and Simon, Barry},
     TITLE = {Periodic {J}acobi matrices on trees},
   JOURNAL = {Adv. Math.},
    VOLUME = {370},
      YEAR = {2020},
     PAGES = {107241},
       DOI = {10.1016/j.aim.2020.107241},
}

@article{MatYat_jfa02,
    AUTHOR = {Mathai, Varghese and Yates, Stuart},
     TITLE = {Approximating spectral invariants of {H}arper operators on graphs},
   JOURNAL = {J. Funct. Anal.},
    VOLUME = {188},
      YEAR = {2002},
    NUMBER = {1},
     PAGES = {111--136},
       DOI = {10.1006/jfan.2001.3841},
}

@article{LenPeyVes_mpag07,
    AUTHOR = {Lenz, Daniel and Peyerimhoff, Norbert and Veseli\'c, Ivan},
     TITLE = {Groupoids, von {N}eumann algebras and the integrated density of
              states},
   JOURNAL = {Math. Phys. Anal. Geom.},
    VOLUME = {10},
      YEAR = {2007},
    NUMBER = {1},
     PAGES = {1--41},
       DOI = {10.1007/s11040-007-9019-2},
}

@article {Sun_cjm92,
    AUTHOR = {Sunada, Toshikazu},
     TITLE = {Group {$C^*$}-algebras and the spectrum of a periodic
              {S}chr{\"o}dinger operator on a manifold},
   JOURNAL = {Canad. J. Math.},
  FJOURNAL = {Canadian Journal of Mathematics. Journal Canadien de
              Math{\'e}matiques},
    VOLUME = {44},
      YEAR = {1992},
    NUMBER = {1},
     PAGES = {180--193},
   MRCLASS = {58G25 (19K14 46L80 58G12)},
  MRNUMBER = {MR1152674 (93c:58223)},
}

@article {Bor_asens20,
    AUTHOR = {Bordenave, Charles},
     TITLE = {A new proof of {F}riedman's second eigenvalue theorem and its
              extension to random lifts},
   JOURNAL = {Ann. Sci. {\'E}c. Norm. Sup{\'e}r. (4)},
    VOLUME = {53},
      YEAR = {2020},
    NUMBER = {6},
     PAGES = {1393--1439},
       DOI = {10.24033/asens.2450},
}

@book {Serre_Trees,
    AUTHOR = {Serre, Jean-Pierre},
     TITLE = {Trees},
      NOTE = {Translated from the French by John Stillwell},
 PUBLISHER = {Springer-Verlag, Berlin-New York},
      YEAR = {1980},
       DOI = {10.1007/978-3-642-61856-7},
}

@incollection {Sun_lnm88,
    AUTHOR = {Sunada, T.},
     TITLE = {Fundamental groups and {L}aplacians},
 BOOKTITLE = {Geometry and analysis on manifolds ({K}atata/{K}yoto, 1987)},
    SERIES = {Lecture Notes in Math.},
    VOLUME = {1339},
     PAGES = {248--277},
 PUBLISHER = {Springer},
   ADDRESS = {Berlin},
      YEAR = {1988},
   MRCLASS = {58G25 (11F72 22E46)},
  MRNUMBER = {MR961485 (89i:58151)},
       DOI = {10.1007/BFb0083059},
       URL = {http://dx.doi.org/10.1007/BFb0083059},
}

@book {Kato_perturbation,
    AUTHOR = {Kato, Tosio},
     TITLE = {Perturbation theory for linear operators},
    SERIES = {Classics in Mathematics},
      NOTE = {Reprint of the 1980 edition},
 PUBLISHER = {Springer-Verlag},
   ADDRESS = {Berlin},
      YEAR = {1995},
     PAGES = {xxii+619},
   MRCLASS = {47A55 (46-00 47-00)},
  MRNUMBER = {MR1335452 (96a:47025)},
}

@article {Fie_cmj75,
    AUTHOR = {Fiedler, Miroslav},
     TITLE = {Eigenvectors of acyclic matrices},
   JOURNAL = {Czechoslovak Math. J.},
    VOLUME = {25(100)},
      YEAR = {1975},
    NUMBER = {4},
     PAGES = {607--618},
   MRCLASS = {15A18},
}

@book {HornJohnson,
    AUTHOR = {Horn, R. A. and Johnson, C. R.},
     TITLE = {Matrix analysis},
   EDITION = {Second},
 PUBLISHER = {Cambridge University Press, Cambridge},
      YEAR = {2013},
     PAGES = {xviii+643},
      ISBN = {978-0-521-54823-6},
   MRCLASS = {15-01},
}

@misc{AnaPop_factors,
    AUTHOR = {Anantharaman, Claire and Popa, Sorin},
     TITLE = {An introduction to {II}$_1$ factors},
      NOTE = {Book draft, \url{https://www.math.ucla.edu/~popa/Books/IIun.pdf}},
}

@article{JahTel_prsa37,
    AUTHOR = {Jahn, H. A. and Teller, E.},
     TITLE = {Stability of polyatomic molecules in degenerate electronic
              states. {I}. {O}rbital degeneracy},
   JOURNAL = {Proc. R. Soc. Lond. A},
    VOLUME = {161},
      YEAR = {1937},
     PAGES = {220--235},
}

@book{DollSchulzBaldesWaterstraat_SpectralFlow,
    AUTHOR = {Doll, Nora and Schulz-Baldes, Hermann and Waterstraat, Nils},
     TITLE = {Spectral flow. {A} functional analytic and index-theoretic
              approach},
    SERIES = {De Gruyter Studies in Mathematics},
    VOLUME = {94},
 PUBLISHER = {De Gruyter, Berlin},
      YEAR = {2023},
       DOI = {10.1515/9783111172477},
}

\end{document}